\documentclass[11pt]{article}
\usepackage[letterpaper,margin=1in]{geometry}
\usepackage[T1]{fontenc}
\usepackage{lmodern}
\usepackage{amsmath,amssymb,amsthm,microtype,xcolor,tikz,needspace}
\usetikzlibrary{arrows.meta,positioning}
\microtypesetup{expansion=false}
\usepackage[hidelinks]{hyperref}
\AtBeginDocument{\setlength{\abovedisplayskip}{6pt plus 2pt minus 2pt}\setlength{\belowdisplayskip}{6pt plus 2pt minus 2pt}\setlength{\abovedisplayshortskip}{3pt plus 2pt}\setlength{\belowdisplayshortskip}{4pt plus 2pt minus 2pt}}
\newtheorem{theorem}{Theorem}[section]
\newtheorem{proposition}[theorem]{Proposition}
\newtheorem{corollary}[theorem]{Corollary}
\newtheorem{lemma}[theorem]{Lemma}
\newcommand{\kk}{\Bbbk}
\newcommand{\g}{\mathfrak g}
\newcommand{\osp}{\mathfrak{osp}}
\newcommand{\Hom}{\operatorname{Hom}}
\newcommand{\soc}{\operatorname{soc}}
\newcommand{\hd}{\operatorname{hd}}
\title{Tensor products, invariants, and centralizers for restricted $\osp(1|2)$}
\author{\normalsize Edward Janosko and Lilit Martirosyan}
\date{}
\hypersetup{pdftitle={Tensor products, invariants, and centralizers for restricted osp(1|2)},pdfauthor={Edward Janosko and Lilit Martirosyan}}
\begin{document}
\maketitle

\begin{abstract}
Let $W$ be the natural $\osp(1|2)$-module over an algebraically closed
field of characteristic $p>2$. We compute tensor products of restricted
simple, baby Verma, and projective modules, with all parity shifts.
In tensor powers of $W$, projective summands first occur in degree $p$.
The first odd invariants occur in degree $3p-1$, where we construct
an explicit basis of two vectors. The even invariant dimension first
exceeds its characteristic-zero value in degree $4p-1$, by three.
For every $n$, a decomposition into indecomposable summands gives
a basis and a multiplication table for the full even centralizer on
$W^{\otimes n}$. For $p=3$ and $n=3$, adjoining one
explicit projection to the $14$-dimensional Brauer image gives the
$15$-dimensional centralizer.
\end{abstract}

\section*{Introduction}

Let $\kk$ be an algebraically closed field of characteristic $p>2$,
let $\g=\osp(1|2)$, and let $W$ be its natural module, of graded
dimension $(1\mid2)$.
We study how positive characteristic changes the invariant tensors of $W$.
We work with finite-dimensional supermodules for the restricted enveloping
superalgebra $A=u(\g)$ and maps that preserve parity. Since the odd
generators $q_+,q_-$ generate $\g$, the invariant space is
$$
(W^{\otimes n})^\g
=\{w:xw=0\text{ for every }x\in\g\}
=\ker q_+\cap\ker q_-.
$$
The generators act on tensor powers with the usual super signs.

Tensor powers first acquire projective summands in degree $p$.
Their invariant dimensions nevertheless agree with characteristic zero
through degree $3p-2$.
In degree $3p-1$, two additional invariant vectors appear, both odd:
$$
\dim\bigl((W^{\otimes n})^\g\bigr)_{\bar1}=0\quad(0\le n<3p-1),
\qquad
\dim\bigl((W^{\otimes(3p-1)})^\g\bigr)_{\bar1}=2.
$$
Theorems~\ref{thm:firstodd} and \ref{thm:explicit} prove this and construct
a basis with integer weights $p$ and $-p$.
Theorem~\ref{thm:uniform-gf} gives rational generating functions for both
parity dimensions. Corollary~\ref{cor:first-classical-differences} shows
that the even dimension first changes in degree $4p-1$, by $3$.
For $p=3$, the first additional invariants occur in degree $8$:
the graded dimension is $(91\mid2)$, compared with $(91\mid0)$ over $\mathbb C$.

For $0\le j<p$, let $L(j)$ and $Z(j)$ be the simple and baby Verma
modules with an even highest vector of weight $j$, and let $P(j)$ be
the projective cover of $L(j)$. Write $\Pi$ for parity change.
Their module structures are known \cite[Sections~6.2 and 6.5]{WZ};
the projective--baby Verma exact sequence is given in
\cite[Section~5.3.2, after Proposition~5.4]{Liu}.
We set $V=L(1)$ and $W=\Pi V$ and determine the tensor products among
these three families, with all parity shifts
(Theorems~\ref{thm:fundamental}, \ref{thm:general}, and \ref{thm:ZZ},
and Corollary~\ref{cor:projective-rest}).
These families form part of the broader classification in \cite[Section~5]{Liu}.
Their finite direct sums and parity changes are closed under tensor products;
Section~\ref{sec:ring} gives the resulting Green subrings.

The proofs construct highest vectors and identify the modules they generate.
At the labels $0$ and $p-1$, we compute the socle and use it to
identify the projective summand.
Repeated tensoring with $V$ gives recurrences for the $4p$ multiplicities
of $L(j),\Pi L(j),P(j),\Pi P(j)$.
Invariants are counted in the socles of these summands:
$\soc P(0)\cong L(0)$ contributes an invariant line even though $L(0)$
is not a direct summand of $P(0)$.

The tensor decompositions also determine the even centralizer
$\mathcal C_n=\operatorname{End}_A(W^{\otimes n})$.
Theorem~\ref{thm:centralizer-structure} gives a basis and its
multiplication after a decomposition into indecomposable summands has
been chosen. Corollary~\ref{cor:centralizer-tower} then generates the
whole tower from degrees at most $3p$ and the contraction maps.
The Brauer algebra image can be smaller than $\mathcal C_n$ even when
$\dim\mathcal C_n$ agrees with its characteristic-zero value.
For $p=3$, this already happens in degree $3$: the Brauer image has
dimension $14$, while $\mathcal C_3$ has dimension $15$.
Proposition~\ref{prop:centralizer-three} gives the additional projection
and a presentation of the full algebra in this case.

The characteristic-zero tensor rules and orthosymplectic invariant
theory provide the comparison \cite{Rasmussen,KKO,LZPf}.
There the tensor products are semisimple, and the invariants of the
natural $(1\mid2)$-dimensional module are all even.
Their dimensions are the Riordan numbers \cite{Bernhart,CDY}.
Section~\ref{sec:classical} retains the odd generators and their tensor
signs and also states the comparison with the ordinary Lie algebra $\mathfrak{sl}_2$.
Marin and Wagner use Bratteli diagrams to study tensor centralizers
associated with $\mathfrak{sl}(2|1)$ and the Links--Gould invariant
\cite[Section~4]{MW}.

There is a close numerical comparison with quantum tensor products.
For $\mathfrak{osp}_q(1|2)$ at a root of unity of odd order $N\ge3$,
Karakhanyan and Khachatryan combine terms of dimensions $r$ and $4N-r$
into an indecomposable of dimension $4N$.
The first non-simple indecomposable in powers of the three-dimensional module
occurs in degree $N$ \cite[Section~5.2, equations~(61)--(64)]{KarKh}.
For $N=p$, these dimensions and this degree agree with the pattern here.
We prove the modular formulas directly in the restricted category, including parities.
For two simple factors, the ranges of simple and projective summands in
Theorem~\ref{thm:general} agree with the restricted quantum
$\mathfrak{sl}_2$ formulas of Suter and Kondo--Saito \cite{Suter,KS}.
In the notation of \cite[Theorem~3.1.5]{KS}, the integer parameter is
$2p$ and our label $j$ is replaced by $2j+1$. A related polynomial presentation appears in
\cite[(2.15)--(2.16)]{PRR}. For the two-dimensional module of restricted
quantum $\mathfrak{sl}_2$ at a primitive $2\ell$th root of unity,
additional centralizer operators first occur on $2\ell-1$ tensor
factors \cite{GST,Moore}.

Coulembier, Etingof, Kleshchev, and Ostrik show that the Brauer algebra
action need not generate all invariant endomorphisms of tensor powers
of the natural representation in certain other orthosymplectic ranks
\cite[Section~3.4]{CEKO}.
Tilting modules for $SOSp(1|2)$ enter the discussion of
positive-characteristic level-rank duality in \cite[Remark~5.10]{CEO}.
These works concern supergroup representations; the latter comparison
uses semisimplified tilting categories. Here we compute invariant vectors
for the restricted Lie superalgebra, including contributions from projective summands.

Sections~\ref{sec:odd} and \ref{sec:uniform-invariants}
construct and count the invariant tensors of $W$.
Section~\ref{sec:centralizer} gives a basis and multiplication table for
the full even centralizer on $W^{\otimes n}$. Section~\ref{sec:three} gives the
invariant dimensions for $p=3$.

\section{Modules and parity}\label{sec:modules}

Let $\kk$ be algebraically closed of characteristic $p>2$.
The Lie superalgebra $\g=\osp(1|2)$ has even generators $e,h,f$ and
odd generators $q_+,q_-$.
Write $|a|=0$ when $a$ is even and $|a|=1$ when it is odd.
In the enveloping algebra, the supercommutator of homogeneous elements is
$[a,b]=ab-(-1)^{|a||b|}ba$.
We use the relations
$$
\begin{gathered}
{}[h,e]=2e,\quad [h,f]=-2f,\quad [e,f]=h,\quad [h,q_\pm]=\pm q_\pm,\\
[e,q_-]=-q_+,\quad [f,q_+]=-q_-,\quad [e,q_+]=[f,q_-]=0,\\
q_+q_-+q_-q_+=h,\qquad q_+^2=e,\qquad q_-^2=-f.
\end{gathered}
$$
The relations $[e,q_+]=[f,q_-]=0$ include the odd triple-bracket
relations required in characteristic $3$
\cite[Section~7.1, equation~(52)]{BGLL}.
Let $A=U(\g)/(e^p,f^p,h^p-h)$.
An $A$-supermodule is a graded vector space $M=M_{\bar0}\oplus M_{\bar1}$
with $A_{\bar i}M_{\bar j}\subseteq M_{\overline{i+j}}$.
An even module map $f:M\to N$ is linear and satisfies
$f(av)=af(v)$ and $f(M_{\bar i})\subseteq N_{\bar i}$.
All modules below are finite-dimensional supermodules, all submodules are graded,
and all module maps are even.
For homogeneous vectors and a homogeneous Lie generator $a$,
$$
a(v\otimes w)=av\otimes w+(-1)^{|a||v|}v\otimes aw,
\qquad a(\pi v)=(-1)^{|a|}\pi(av).
$$
Here $|v|\in\{0,1\}$ is the parity of $v$, and $\pi v\in\Pi M$
has parity $|v|+1$ modulo $2$.

Let $B\subset A$ be generated by $h,q_+$.
For $\lambda\in\mathbb F_p$, let $\kk_\lambda$ be the one-dimensional
even $B$-module with $h1=\lambda1$ and $q_+1=0$.
The baby Verma module $Z(\lambda)=A\otimes_B\kk_\lambda$ has basis
$v_i=q_-^i\otimes1$, $0\le i<2p$, by restricted PBW
\cite[Proposition~2.4]{WZ}. Its actions are
$$
\begin{gathered}
|v_i|=i\pmod2,\qquad hv_i=(\lambda-i)v_i,\qquad q_-v_i=v_{i+1},\\
q_+v_{2r}=-rv_{2r-1},\qquad
q_+v_{2r+1}=(\lambda-r)v_{2r},\qquad v_{-1}=v_{2p}=0.
\end{gathered}
$$
These are the formulas of \cite[Section~6.2, equations (6.1)--(6.5)]{WZ}
with an even highest vector.
Labels $0\le\lambda<p$ are integers; weights are their images in $\kk$.
A highest vector is a nonzero homogeneous eigenvector of $h$ killed by $q_+$.
We use the following description from \cite[Section~6.5, Proposition~6.3]{WZ},
with both choices of parity.

\begin{lemma}\label{lem:Z}
The unique nonzero proper submodule of $Z(\lambda)$ is
$\operatorname{span}\{v_{2\lambda+1},\ldots,v_{2p-1}\}$.
The quotient $L(\lambda)$ is simple, with the same actions on
$v_0,\ldots,v_{2\lambda}$. There is a nonsplit exact sequence
$$
0\longrightarrow\Pi L(p-1-\lambda)\longrightarrow Z(\lambda)
\longrightarrow L(\lambda)\longrightarrow0.
$$
The simple $A$-supermodules, up to even isomorphism, are
$L(\lambda),\Pi L(\lambda)$, $0\le\lambda<p$.
Their graded dimensions, meaning $(\dim M_{\bar0}\mid\dim M_{\bar1})$, are
$$
\dim L(\lambda)=(\lambda+1\mid\lambda),\qquad
\dim Z(\lambda)=(p\mid p).
$$
In particular, $\dim_\kk L(\lambda)=2\lambda+1$ and $\dim_\kk Z(\lambda)=2p$.
\end{lemma}

\begin{proof}
The pairs $(\lambda-i,\,i\bmod2)$ are distinct for $0\le i<2p$.
Indeed, equal weights require that the indices differ by $p$, and then
their parities are different. Thus every graded $h$-stable subspace is
spanned by some of the $v_i$.
The only zero coefficients in $q_+v_i$ are at $i=0$ and $i=2\lambda+1$.
If a submodule contains $v_i$ with $i\le2\lambda$, repeated application
of $q_+$ gives $v_0$, and repeated application of $q_-$ then gives all
of $Z(\lambda)$. If it contains $v_i$ with $i\ge2\lambda+1$, the same
argument gives every vector from $v_{2\lambda+1}$ through $v_{2p-1}$.
Their span is stable under $h,q_+,q_-$, so it is the unique nonzero
proper submodule. This also proves that it and the quotient are simple,
and that the exact sequence does not split.

The submodule has highest vector $v_{2\lambda+1}$ of weight
$p-1-\lambda$ and parity $1$.
If $w_i$ is the standard basis of $L(p-1-\lambda)$, the even isomorphism
onto this submodule is
$$
\pi w_i\longmapsto(-1)^i v_{2\lambda+1+i}.
$$
Every simple module contains a homogeneous $h$-eigenvector in
$\ker q_+$, since $q_+^{2p}=0$ and $h^p=h$.
It is therefore a quotient of a parity change of a baby Verma module.
The two possible parities give $L(\lambda)$ and $\Pi L(\lambda)$.
Their different graded dimensions exclude an even isomorphism.
Counting the even and odd basis vectors gives the stated dimensions.
\end{proof}

\begin{lemma}\label{lem:string}
If $u\ne0$, $q_+u=0$, $hu=\nu u$, $0\le\nu<p$, and $|u|=\epsilon$,
then
$$
Au\cong
\begin{cases}
\Pi^\epsilon L(\nu),&q_-^{2\nu+1}u=0,\\
\Pi^\epsilon Z(\nu),&q_-^{2\nu+1}u\ne0.
\end{cases}
$$
In the second case, $u,q_-u,\ldots,q_-^{2p-1}u$ form a basis.
Here $Au$ is the submodule generated by $u$.
\end{lemma}
\begin{proof}
The even surjection
$$
\Pi^\epsilon Z(\nu)\longrightarrow Au,\qquad
\pi^\epsilon v_i\longmapsto(-1)^{\epsilon i}q_-^iu
$$
has kernel $0$ or the proper submodule in Lemma~\ref{lem:Z}.
Its value at $\pi^\epsilon v_{2\nu+1}$ distinguishes the two cases.
\end{proof}

We write $[M:S]$ for the composition multiplicity of a simple module $S$
in $M$ \cite[Theorem~1.1.4]{Benson}.

\begin{lemma}\label{lem:dual}
Each simple module $S$ satisfies $S^*\cong S$ by an even map.
Consequently, $[M^*:S]=[M:S]$.
\end{lemma}
\begin{proof}
For $a\in\g$, the dual action is
$(a\phi)(v)=-(-1)^{|a||\phi|}\phi(av)$.
The dual of a simple module is simple.
The functional dual to $v_{2\lambda}$ is killed by $q_+$ and has
weight $\lambda$ and parity $0$.
Thus $L(\lambda)^*\cong L(\lambda)$.
For $\Pi L(\lambda)$ the same functional has parity $1$, giving
$(\Pi L(\lambda))^*\cong\Pi L(\lambda)$.
Dualizing a composition series proves the last assertion.
\end{proof}

The socle $\soc M$ is the sum of the simple submodules of $M$;
the head $\hd M$ is its largest semisimple quotient.
Let $P(\lambda)$ be the projective cover of $L(\lambda)$: the
indecomposable projective module whose head is $L(\lambda)$.
Here a module is projective if every map from it to a quotient lifts
to the module before taking the quotient.
For ordinary modules, Liu gives the projective covers and their baby
Verma filtrations
\cite[Section~5.3.2, Proposition~5.4 and the following exact sequences]{Liu}.
We determine the parities below.

\begin{lemma}\label{lem:graded-socle}
Every projective module is injective, and
$\soc P(\lambda)\cong\hd P(\lambda)\cong L(\lambda)$ by even maps.
\end{lemma}
\begin{proof}
Use the PBW filtration in which each Lie generator has degree one.
The unique PBW monomial of maximal degree is
$$
\omega=f^{p-1}q_-h^{p-1}e^{p-1}q_+,
\qquad \deg\omega=3p-1.
$$
Let $\ell(a)$ be its coefficient in $a$.
In the associated graded algebra, each PBW monomial pairs with its
complement to give $\omega$, with coefficient $1$ or $-1$.
Thus $(a,b)\mapsto\ell(ab)$ is nondegenerate.
The monomial $\omega$ is even, so $\ell$ vanishes on odd elements.
Bracketing with $q_+$ or $q_-$ does not increase PBW degree.
The bracket of either generator with $\omega$ is odd, while the
bracket with any other PBW monomial has degree less than $3p-1$.
Consequently $\ell([q_\pm,a])=0$ for every $a$.
Since $q_+,q_-$ generate $A$, moving these generators successively
around the product gives
$$
\ell(ab)=(-1)^{|a||b|}\ell(ba)
$$
for homogeneous $a,b$.

Adjoin an element $g$ with $g^2=1$ and $ga=(-1)^{|a|}ag$, and put
$H=A\oplus Ag$. An $H$-module is the same as a graded $A$-module:
$g$ acts by $1$ on its even part and by $-1$ on its odd part.
Define $\tau(a+bg)=\ell(b)$. Its product pairing is nondegenerate,
since it pairs $A$ with $Ag$ by $\ell$.
For homogeneous $a,b$ and $i,j\in\{0,1\}$,
$$
\tau((ag^i)(bg^j))=
\begin{cases}
(-1)^{i|b|}\ell(ab),&i+j\equiv1\pmod2,\\
0,&i+j\equiv0\pmod2.
\end{cases}
$$
If $\ell(ab)\ne0$, then $|a|=|b|$. The preceding identity for
$\ell$ therefore gives $\tau((ag^i)(bg^j))=\tau((bg^j)(ag^i))$.
Thus $H$ is a symmetric algebra.
By \cite[Proposition~1.6.2 and Theorem~1.6.3]{Benson}, its projectives
are injective, and each indecomposable projective has isomorphic head
and socle. Since $H$-modules are graded $A$-modules with even maps,
this gives $\soc P(\lambda)\cong\hd P(\lambda)\cong L(\lambda)$
by even maps.
\end{proof}
Put $\mu=p-1-\lambda$. By \cite[Proposition~6.3(iii)]{WZ},
$P(\lambda)$ has a submodule $K$ such that $K$ and $P(\lambda)/K$
are $Z(\lambda)$ and $Z(\mu)$, in some order and up to parity shift.
Both have dimension $2p$, so $\dim_\kk P(\lambda)=4p$.

The simple head of $P(\lambda)/K$ is a quotient of $P(\lambda)$,
so it is $L(\lambda)$. By Lemma~\ref{lem:Z}, this gives
$P(\lambda)/K\cong Z(\lambda)$.
The socle of $K$ lies in $\soc P(\lambda)\cong L(\lambda)$
by Lemma~\ref{lem:graded-socle}. Since $\soc Z(\mu)\cong\Pi L(\lambda)$
by Lemma~\ref{lem:Z}, we get $K\cong\Pi Z(\mu)$. Thus
$$
0\longrightarrow\Pi Z(\mu)\longrightarrow P(\lambda)
\longrightarrow Z(\lambda)\longrightarrow0.
$$
This also applies when $\lambda=(p-1)/2$.
By Lemma~\ref{lem:Z}, the composition factors of $P(\lambda)$
are two copies each of $L(\lambda)$ and $\Pi L(\mu)$.

\begin{lemma}\label{lem:recognition}
If $\dim_\kk N=4p$ and $\soc N\cong\Pi^\epsilon L(\nu)$, then
$N\cong\Pi^\epsilon P(\nu)$.
\end{lemma}
\begin{proof}
Put $Q=\Pi^\epsilon P(\nu)$. By Lemma~\ref{lem:graded-socle},
$Q$ is injective and $\soc Q\cong\soc N$. Thus an isomorphism
$\soc N\to\soc Q$ extends to a map $f:N\to Q$.
If $\ker f\ne0$, it contains a simple submodule of $N$.
This submodule lies in $\soc N$, where $f$ is injective.
Hence $f$ is injective. Since $N$ and $Q$ both have dimension $4p$,
$f$ is an isomorphism.
\end{proof}

\begin{proposition}\label{prop:projective}
For every module $M$,
$$
P(\lambda)\otimes M\cong
\bigoplus_{\kappa=0}^{p-1}\ \bigoplus_{\epsilon=0}^1
\bigl(\Pi^\epsilon P(\kappa)\bigr)^{
\oplus[\Pi^\epsilon L(\kappa)\otimes M:L(\lambda)]}.
$$
\end{proposition}
\begin{proof}
Put $S=\Pi^\epsilon L(\kappa)$. The module $P(\lambda)\otimes M$
is projective by \cite[Proposition~4.2.12]{EGNO}.
Since $\Pi^\epsilon P(\kappa)$ is the projective cover of $S$,
its multiplicity as a summand is $\dim\Hom_A(P(\lambda)\otimes M,S)$.
By \cite[Propositions~2.10.8 and 6.1.2]{EGNO},
$$
\begin{aligned}
\dim\Hom_A(P(\lambda)\otimes M,S)
&=\dim\Hom_A(P(\lambda),S\otimes M^*)\\
&=[S\otimes M^*:L(\lambda)].
\end{aligned}
$$
By Lemma~\ref{lem:dual}, $M^*$ and $M$ have the same composition
factors with the same multiplicities. Since tensoring with $S$ is
exact, the same holds for $S\otimes M^*$ and $S\otimes M$.
Thus the required multiplicity is $[S\otimes M:L(\lambda)]$.
\end{proof}

\section{Tensoring with \texorpdfstring{$L(1)$}{L(1)}}\label{sec:fundamental}

Let $V=L(1)$, with basis $x_0,x_1,x_2$, and let $v_j$ be the standard
basis vectors of $L(\lambda)$ or $Z(\lambda)$. The tensor action is
$$
q_\pm(x_i\otimes v_j)
=q_\pm x_i\otimes v_j+(-1)^i x_i\otimes q_\pm v_j.
$$
Give $x_i\otimes v_j$ degree $i+j$. In degree $d$, the weight is
$\lambda+1-d$ and the parity is $d\bmod 2$. Since $q_+$ lowers
degree by one and $q_-$ raises it by one, we can solve $q_+u=0$
one degree at a time.

\begin{lemma}\label{lem:threevectors}
In $V\otimes L(\lambda)$ for $1\le\lambda<p$, or in $V\otimes Z(\lambda)$ for $0\le\lambda<p$, let
$$
u_+=x_0\otimes v_0,\quad
u_0=x_0\otimes v_1-\lambda x_1\otimes v_0,\quad
u_-=x_0\otimes v_2+x_1\otimes v_1-\lambda x_2\otimes v_0.
$$
These are highest vectors of weights $\lambda+1,\lambda,\lambda-1$ and parities $0,1,0$.

\noindent In $V\otimes L(\lambda)$,
$$
\begin{aligned}
Au_+&\cong L(\lambda+1),\qquad Au_0\cong\Pi L(\lambda)
  &&(1\le\lambda\le p-2),\\
Au_-&\cong L(\lambda-1) &&(1\le\lambda<p).
\end{aligned}
$$
In $V\otimes Z(\lambda)$,
$$
\begin{aligned}
Au_+&\cong Z(\lambda+1),\qquad Au_0\cong\Pi Z(\lambda)
  &&(0\le\lambda\le p-2),\\
Au_+&\cong Z(0) &&(\lambda=p-1),\\
Au_-&\cong Z(\lambda-1) &&(1\le\lambda<p).
\end{aligned}
$$
\end{lemma}

\begin{proof}
In degrees $1$ and $2$, the tensor action gives
$$
\begin{aligned}
q_+(a x_0\otimes v_1+b x_1\otimes v_0)
&=(\lambda a+b)x_0\otimes v_0,\\
q_+(a x_0\otimes v_2+b x_1\otimes v_1+c x_2\otimes v_0)
&=(b-a)x_0\otimes v_1-(\lambda b+c)x_1\otimes v_0.
\end{aligned}
$$
The first expression vanishes when $b=-\lambda a$, and the second
when $b=a$ and $c=-\lambda a$. This gives $u_0$ and $u_-$.
Also $q_+u_+=0$. Their degrees give the stated weights and parities.

By Lemma~\ref{lem:string}, each highest vector generates either a
simple module or a baby Verma module. A baby Verma string has $2p$
vectors, one in each of $2p$ consecutive degrees.

In $V\otimes L(\lambda)$ the degrees run from $0$ to $2\lambda+2$.
For $\lambda\le p-2$ there are fewer than $2p$ degrees, so all three
vectors generate simple modules. For $\lambda=p-1$, the string from
$u_-$ starts in degree $2$ and ends by degree $2p$. It too has fewer
than $2p$ vectors. This proves the assertions for $V\otimes L(\lambda)$.

In $V\otimes Z(\lambda)$, the terms of $u_+,u_0,u_-$ with first
factor $x_0$ start at $v_0,v_1,v_2$, respectively. Each application
of $q_-$ advances this term by one place, with coefficient $1$,
until it reaches $v_{2p-1}$. No other term can cancel it, since
$q_-$ never decreases the first index. Thus the three strings have
at least $2p$, $2p-1$, and $2p-2$ vectors, respectively.

The first string has the full baby Verma length for every $\lambda$.
For $u_0$ with $\lambda\le p-2$, the possible simple module has
dimension $2\lambda+1\le 2p-3$. For $u_-$ with $\lambda\ge1$, it has
dimension $2\lambda-1\le 2p-3$. Both strings are longer than these
dimensions, so they also give baby Verma modules. The labels and
parities follow from the highest vectors, with $\lambda+1=0$ in
$\kk$ when $\lambda=p-1$.
\end{proof}

\begin{theorem}\label{thm:fundamental}
The tensor products with $V=L(1)$ are
$$
\begin{aligned}
V\otimes L(0)&\cong L(1),\\
V\otimes L(\lambda)&\cong L(\lambda+1)\oplus\Pi L(\lambda)\oplus L(\lambda-1)
&& (1\le\lambda\le p-2),\\
V\otimes L(p-1)&\cong L(p-2)\oplus\Pi P(p-1),\\
V\otimes Z(0)&\cong Z(1)\oplus P(p-1),\\
V\otimes Z(\lambda)&\cong Z(\lambda+1)\oplus\Pi Z(\lambda)\oplus Z(\lambda-1)
&& (1\le\lambda\le p-2),\\
V\otimes Z(p-1)&\cong Z(p-2)\oplus\Pi P(p-1).
\end{aligned}
$$
\end{theorem}

\begin{proof}
Since $L(0)=\kk$, we have $V\otimes L(0)\cong L(1)$.

\smallskip
\noindent\emph{The range $1\le\lambda\le p-2$.}
Lemma~\ref{lem:threevectors} gives the three submodules
$Au_+,Au_0,Au_-$. In $V\otimes L(\lambda)$ they are pairwise
nonisomorphic simples. In $V\otimes Z(\lambda)$,
Lemma~\ref{lem:Z} gives their socles as
$\Pi L(p-2-\lambda)$, $L(p-1-\lambda)$, and $\Pi L(p-\lambda)$,
respectively.

In both cases the three socles are simple and pairwise nonisomorphic.
The first two submodules have zero intersection, since a nonzero
intersection would contain a simple submodule of both. The socle
of their direct sum is the sum of their two socles, so the third
submodule also meets this sum in zero. The dimensions add to
$3(2\lambda+1)$ and $6p$, respectively.

\smallskip
\noindent\emph{The product $V\otimes Z(0)$.}
Let $y=x_1\otimes v_1$, $N=Ay$, and $S=Au_0$.
Here $q_+y=u_0=x_0\otimes v_1$, so $S\subseteq N$.
By Lemma~\ref{lem:threevectors}, $S\cong\Pi Z(0)$.

In $N/S$, the vector $y+S$ is even, has weight $p-1$, and is
killed by $q_+$. Since $q_-$ is odd, the two mixed terms in its
square cancel. For homogeneous $v,w$,
$$
q_-^2(v\otimes w)=q_-^2v\otimes w+v\otimes q_-^2w.
$$
In particular, $q_-^2(x_1\otimes v_j)=x_1\otimes v_{j+2}$.

Thus $q_-^{2p-2}y=x_1\otimes v_{2p-1}$ and
$q_-^{2p-1}y=x_2\otimes v_{2p-1}$. This last vector has degree
$2p+1$, while $S$ has degrees $1,\ldots,2p$. It remains nonzero
in $N/S$, so Lemma~\ref{lem:string} gives $N/S\cong Z(p-1)$.
In particular, $\dim_\kk N=4p$.

To find $\soc N$, we check which highest vectors generate simple
submodules. By Lemma~\ref{lem:Z}, the only simple factors of
$S$ and $N/S$ are $L(p-1)$ and $\Pi L(0)$. In degree $d$ the
weight is $1-d$ and the parity is $d\bmod2$.
A highest vector of $L(p-1)$ must have even degree
$d\equiv2\pmod p$, hence $d=2$.
A highest vector of $\Pi L(0)$ must have odd degree
$d\equiv1\pmod p$, hence $d=1$ or $2p+1$.
A highest vector can have more than one degree component.
Since $q_+$ lowers degree by one, it kills every such component
separately. We therefore compute its kernel in these three degrees:
$$
\begin{aligned}
q_+(a x_0\otimes v_1+b x_1\otimes v_0)
 &=b x_0\otimes v_0,\\
q_+(a x_0\otimes v_2+b x_1\otimes v_1+c x_2\otimes v_0)
 &=(b-a)x_0\otimes v_1-c x_1\otimes v_0,\\
q_+(a x_2\otimes v_{2p-1})
 &=-a x_1\otimes v_{2p-1}+a x_2\otimes v_{2p-2}.
\end{aligned}
$$
The degree-$1$ kernel is spanned by $u_0$. The degree-$2$ kernel
is spanned by $x_0\otimes v_2+x_1\otimes v_1=q_-u_0$.
The degree-$(2p+1)$ kernel is zero.

Now $u_0$ generates the whole baby Verma module $S$, while
$q_-u_0$ generates its simple socle $L(p-1)$ by Lemma~\ref{lem:Z}.
These are all the possible highest vectors for simple submodules
of $N$, so $\soc N\cong L(p-1)$. Lemma~\ref{lem:recognition}
gives $N\cong P(p-1)$. The other submodule $Au_+\cong Z(1)$
has socle $\Pi L(p-2)$, so $Au_+\cap N=0$. Their dimensions add
to $4p+2p=6p$.

\smallskip
\noindent\emph{The products $V\otimes Z(p-1)$ and $V\otimes L(p-1)$.}
The same calculation applies to both. For $L(p-1)$, set
$v_{2p-1}=0$ throughout.

Let $y=x_1\otimes v_0$, $N=Ay$, and $S=Au_+$. We have $q_+y=u_+$.
The vector $u_+$ has weight $0$, and
$q_-u_+=x_1\otimes v_0+x_0\otimes v_1\ne0$.
Hence $S\cong Z(0)$ by Lemma~\ref{lem:string}.

In $N/S$, the vector $y+S$ is an odd highest vector of weight $p-1$.
As above, $q_-^{2p-2}y=x_1\otimes v_{2p-2}$, so
$$
q_-^{2p-1}y=x_2\otimes v_{2p-2}-x_1\otimes v_{2p-1}.
$$
The first term is nonzero in both tensor products. The vector has
degree $2p$, while $S$ has degrees $0,\ldots,2p-1$.
Thus $N/S\cong\Pi Z(p-1)$ by Lemma~\ref{lem:string}, and
$\dim_\kk N=4p$.

By Lemma~\ref{lem:Z}, the only possible simple submodules of $N$
are copies of $L(0)$ or $\Pi L(p-1)$. Here degree $d$ has weight
$-d$ in $\kk$. A highest vector of $L(0)$ has even degree
$d\equiv0\pmod p$, hence $d=0$ or $2p$.
A highest vector of $\Pi L(p-1)$ has odd degree
$d\equiv1\pmod p$, hence $d=1$ or $2p+1$.
Again, $q_+$ kills each degree component separately.
In degrees $0$ and $1$ we have
$$
\begin{aligned}
q_+(x_0\otimes v_0)&=0,\\
q_+(a x_0\otimes v_1+b x_1\otimes v_0)
 &=(b-a)x_0\otimes v_0.
\end{aligned}
$$
Thus the kernels are spanned by $u_+$ and $q_-u_+$, respectively.
In degrees $2p$ and $2p+1$, the calculation is
$$
\begin{aligned}
q_+(a x_1\otimes v_{2p-1}+b x_2\otimes v_{2p-2})
 &=a x_0\otimes v_{2p-1}-b x_1\otimes v_{2p-2}\\
 &\quad+b x_2\otimes v_{2p-3},\\
q_+(a x_2\otimes v_{2p-1})
 &=-a x_1\otimes v_{2p-1}.
\end{aligned}
$$
For $Z(p-1)$, both kernels are zero. For $L(p-1)$, the only
basis vector in degree $2p$ is $x_2\otimes v_{2p-2}$, and the
first formula shows that its image is nonzero. Degree $2p+1$
is absent.

Thus the only possible highest-vector lines are $\kk u_+$ and
$\kk q_-u_+$. The first generates $S\cong Z(0)$, and the second
generates $\soc S\cong\Pi L(p-1)$. Hence
$\soc N\cong\Pi L(p-1)$, and Lemma~\ref{lem:recognition} gives
$N\cong\Pi P(p-1)$ in both cases.

In $V\otimes Z(p-1)$, the remaining submodule is
$Au_-\cong Z(p-2)$, with socle $\Pi L(1)$.
In $V\otimes L(p-1)$, it is $Au_-\cong L(p-2)$.
In each case its socle differs from $\Pi L(p-1)$, so its
intersection with $N$ is zero. The dimensions add to $6p$
and $3(2p-1)$, respectively.
\end{proof}

\begin{corollary}\label{cor:VP}
The projective tensor products are
$$
\begin{aligned}
V\otimes P(0)&\cong P(1)\oplus P(p-1)^{\oplus2},\\
V\otimes P(j)&\cong P(j+1)\oplus\Pi P(j)\oplus P(j-1)
&& (1\le j\le p-2),\\
V\otimes P(p-1)&\cong P(p-2)\oplus(\Pi P(p-1))^{\oplus2}.
\end{aligned}
$$
\end{corollary}

\begin{proof}
By Proposition~\ref{prop:projective}, the multiplicity of $\Pi^\epsilon P(k)$ in $V\otimes P(j)$ is
$[\Pi^\epsilon L(k)\otimes V:L(j)]$.
For $1\le j\le p-2$, Theorem~\ref{thm:fundamental} gives multiplicity one at
$(k,\epsilon)=(j-1,0),(j,1),(j+1,0)$ and zero elsewhere.
For $j=0$, it gives one at $(1,0)$ and two at $(p-1,0)$.
For $j=p-1$, it gives one at $(p-2,0)$ and two at $(p-1,1)$.
The two multiplicities at the endpoints come from
$$
[P(p-1):L(p-1)]=[P(p-1):\Pi L(0)]=2.
$$
This proves the three decompositions.
\end{proof}

\section{General tensor products}\label{sec:general}

We now use the preceding formulas to compute products with any simple factor.
Every index below is an integer; a sum over an empty range is zero. We read every exponent of $\Pi$ modulo $2$.

\begin{theorem}\label{thm:general}
Let $0\le\lambda,\mu<p$. Then
$$
\begin{aligned}
L(\lambda)\otimes L(\mu)
\cong{}&\bigoplus_{k=|\lambda-\mu|}^{\min(\lambda+\mu,\,2p-2-\lambda-\mu)}
\Pi^{\lambda+\mu-k}L(k)
\ \oplus\!
\bigoplus_{j=2p-1-\lambda-\mu}^{p-1}\Pi^{\lambda+\mu-j}P(j),\\
Z(\lambda)\otimes L(\mu)
\cong{}&\bigoplus_{k=|\lambda-\mu|}^{\min(\lambda+\mu,\,2p-2-\lambda-\mu)}
\Pi^{\lambda+\mu-k}Z(k)
\ \oplus\!
\bigoplus_{j=2p-1-\lambda-\mu}^{p-1}\Pi^{\lambda+\mu-j}P(j)\\
&\oplus\bigoplus_{i=p-\mu+\lambda}^{p-1}\Pi^{\lambda+\mu-i+1}P(i),\\
P(\lambda)\otimes L(\mu)
\cong{}&\bigoplus_{k=|\lambda-\mu|}^{\min(\lambda+\mu,\,2p-2-\lambda-\mu)}
\Pi^{\lambda+\mu-k}P(k)
\ \oplus\!
\bigoplus_{j=2p-1-\lambda-\mu}^{p-1}\Pi^{\lambda+\mu-j}P(j)^{\oplus 2}\\
&\oplus\bigoplus_{i=p-\mu+\lambda}^{p-1}\Pi^{\lambda+\mu-i+1}P(i)^{\oplus 2}.
\end{aligned}
$$
\end{theorem}

For the proof, use the split Green ring: the free abelian group on
indecomposable modules up to even isomorphism. Let $[M]$ be the sum of the classes of its
indecomposable summands, and define $[M][N]=[M\otimes N]$.
The even isomorphism
$$
M\otimes N\longrightarrow N\otimes M,\qquad
m\otimes n\longmapsto(-1)^{|m||n|}n\otimes m
$$
makes this multiplication commutative.
We impose $[M\oplus N]=[M]+[N]$; a nonsplit exact sequence does not
give this relation.
Krull--Schmidt gives $[M]=[N]$ if and only if $M\cong N$
\cite[Theorem~1.5.7]{EGNO}.
Write $x=[V]$ and $t=[\Pi L(0)]$, so $t^2=1$ and $t[M]=[\Pi M]$.
The relation $[M\oplus N]=[M]+[N]$ permits the following formal differences.
For $-p+1\le k\le2p-2$, define
$$
\begin{aligned}
R_L(k)&=\begin{cases}
-t[L(-k-1)],&k<0,\\
[L(k)],&0\le k<p,\\
t[P(2p-1-k)]-t[L(2p-1-k)],&k\ge p,
\end{cases}\\
R_Z(k)&=\begin{cases}
-t[Z(-k-1)]+[P(p+k)],&k<0,\\
[Z(k)],&0\le k<p,\\
t[P(2p-1-k)]-t[Z(2p-1-k)],&k\ge p,
\end{cases}\\
R_P(k)&=\begin{cases}
-t[P(-k-1)]+2[P(p+k)],&k<0,\\
[P(k)],&0\le k<p,\\
2t[P(2p-1-k)]-t[P(2p-1-k)],&k\ge p.
\end{cases}
\end{aligned}
$$
Thus $R_X(k)$ is defined even when $k$ is outside $0,\ldots,p-1$.
For $k\ge p$ we leave $R_P(k)$ as a difference so that its second
term cancels in the same way as for $R_L(k)$ and $R_Z(k)$.

\begin{lemma}\label{lem:reflection}
For $X=L,Z,P$ and $-p+2\le k\le2p-3$,
$$
xR_X(k)=R_X(k+1)+tR_X(k)+R_X(k-1).
$$
\end{lemma}

\begin{proof}
For $0\le k<p$, substitute Theorem~\ref{thm:fundamental} (Corollary~\ref{cor:VP} for $X=P$); the definitions of $R_X(-1)$ and $R_X(p)$ give exactly its endpoint formulas.
For $-p+2\le k\le-2$,
$1\le-k-1\le p-3$ and $2\le p+k\le p-2$.
Substitute the three-term formulas for $X(-k-1)$ and, for $X=Z$ or $P$, $P(p+k)$.
For $p+1\le k\le2p-3$, put $j=2p-1-k$.
Then $2\le j\le p-2$.
Substitute the formulas for $X(j)$ and $P(j)$, using
$2p-1-(k\pm1)=j\mp1$.
At the two remaining indices $k=-1,p$, direct substitution gives the same expression on both sides, namely
$$
\begin{alignedat}{3}
&k=-1, \quad &&X=L   &&: \quad -t[L(1)],\\
&k=-1,       &&X=Z   &&: \quad -t[Z(1)]+[P(p-2)]+t[P(p-1)],\\
&k=-1,       &&X=P   &&: \quad -t[P(1)]+2[P(p-2)]+2t[P(p-1)],\\
&k=p,        &&X=L,Z &&: \quad t[P(p-2)]-t[X(p-2)]+[P(p-1)],\\
&k=p,        &&X=P   &&: \quad t[P(p-2)]+2[P(p-1)].
\end{alignedat}
$$
These cases give the recurrence for every stated $k$.
\end{proof}

\begin{proof}[Proof of Theorem~\ref{thm:general}]
Fix $\lambda$ and let $X=L,Z$ or $P$.
Tensoring the formula for $V\otimes L(\mu)$ with $X(\lambda)$ gives, for $1\le\mu\le p-2$,
$$
[X(\lambda)\otimes L(\mu+1)]
=(x-t)[X(\lambda)\otimes L(\mu)]-[X(\lambda)\otimes L(\mu-1)].
$$
We claim that
$$
[X(\lambda)\otimes L(\mu)]
=\sum_{k=\lambda-\mu}^{\lambda+\mu}t^{\lambda+\mu-k}R_X(k).
$$
For $\mu=0$ this is $[X(\lambda)]=R_X(\lambda)$; for $\mu=1$ it is Lemma~\ref{lem:reflection}.
For $1\le\mu\le p-2$, every index satisfies
$-p+2\le\lambda-\mu\le k\le\lambda+\mu\le2p-3$.
Lemma~\ref{lem:reflection} and $t^2=1$ give
$$
\begin{aligned}
(x-t)\sum_{k=\lambda-\mu}^{\lambda+\mu}t^{\lambda+\mu-k}R_X(k)
={}&\sum_{k=\lambda-\mu-1}^{\lambda+\mu+1}
t^{\lambda+\mu+1-k}R_X(k)\\
&+\sum_{k=\lambda-\mu+1}^{\lambda+\mu-1}
t^{\lambda+\mu-1-k}R_X(k).
\end{aligned}
$$
The shifted sums have ranges
$[\lambda-\mu+1,\lambda+\mu+1]$ and
$[\lambda-\mu-1,\lambda+\mu-1]$.
Their union and intersection are the two ranges on the right.
On the intersection,
$t^{\lambda+\mu+1-k}=t^{\lambda+\mu-1-k}$.
The proposed sums therefore satisfy the same recurrence, proving the claim.

We now substitute the definitions of $R_X(k)$ for $k<0$ and $k\ge p$.
If $k=-r-1<0$, its $X$-part is
$$
t^{\lambda+\mu-k}(-t[X(-k-1)])=-t^{\lambda+\mu-r}[X(r)].
$$
It cancels the original positive term with label $r$, for $0\le r\le\mu-\lambda-1$.
For $X=Z$, the additional term $[P(p+k)]$ remains; for $X=P$, the term $2[P(p+k)]$ remains.
Set $i=p+k$. Since $p$ is odd,
$$
p-\mu+\lambda\le i\le p-1,
\qquad t^{\lambda+\mu-k}[P(p+k)]=t^{\lambda+\mu-i+1}[P(i)].
$$
If $k\ge p$, put $j=2p-1-k$. For $X=L,Z$ we have
$$
t^{\lambda+\mu-k}R_X(k)
=t^{\lambda+\mu-j}[P(j)]-t^{\lambda+\mu-j}[X(j)],
\quad 2p-1-\lambda-\mu\le j\le p-1.
$$
For $X=P$, the first term on the right is $2t^{\lambda+\mu-j}[P(j)]$.

Each negative $X(j)$-term cancels its original positive term:
$j>\lambda-\mu$ and $j\le p-1<\lambda+\mu$.
The two canceled ranges are disjoint, since
$(2p-1-\lambda-\mu)-(\mu-\lambda-1)=2(p-\mu)>0$.
The remaining $X$-labels are exactly
$|\lambda-\mu|\le k\le\min(\lambda+\mu,2p-2-\lambda-\mu)$.
This interval is nonempty because
$2p-2-\lambda-\mu-|\lambda-\mu|=2(p-1-\max(\lambda,\mu))\ge0$.
The $P(j)$-terms give the first projective sum in the theorem;
the $P(i)$-terms give the additional sum for $X=Z$, and with multiplicity $2$ for $X=P$.
All coefficients are nonnegative, so Krull--Schmidt gives the stated isomorphisms.
\end{proof}

\section{Baby Verma products}\label{sec:baby}

Let $0\le\lambda,\mu<p$.
For an $A$-module $M$, write $M|_B$ for the same vector space with only
the actions of $h,q_+$. In $A\otimes_B M|_B$ we impose
$ab\otimes m=a\otimes bm$ for $b\in B$.

\begin{lemma}\label{lem:tensoridentity}
For every $A$-supermodule $M$, there is an even isomorphism
$$
\begin{aligned}
F:A\otimes_B(\kk_\lambda\otimes M|_B)&\longrightarrow Z(\lambda)\otimes M,\\
a\otimes(1_\lambda\otimes m)&\longmapsto a(v_0\otimes m).
\end{aligned}
$$
\end{lemma}
\begin{proof}
The map $1_\lambda\otimes m\mapsto v_0\otimes m$ preserves parity and the
two $B$-actions, since
$$
\begin{aligned}
h(1_\lambda\otimes m)&=1_\lambda\otimes(\lambda m+hm),&
h(v_0\otimes m)&=v_0\otimes(\lambda m+hm),\\
q_+(1_\lambda\otimes m)&=1_\lambda\otimes q_+m,&
q_+(v_0\otimes m)&=v_0\otimes q_+m.
\end{aligned}
$$
Thus $F$ respects $ab\otimes u=a\otimes bu$ and is an even $A$-map.
Its image contains $v_0\otimes M$. For $1\le i<2p$,
$$
v_i\otimes m=q_-(v_{i-1}\otimes m)-(-1)^{i-1}v_{i-1}\otimes q_-m.
$$
Induction on $i$ shows that $F$ is onto.
The right $B$-basis $1,q_-,\ldots,q_-^{2p-1}$ gives dimension $2p\dim_\kk M$
for both sides. Hence $F$ is an isomorphism.
\end{proof}

\begin{theorem}\label{thm:ZZ}
For $0\le\lambda,\mu<p$, we have
$$
Z(\lambda)\otimes Z(\mu)
\cong(Z(\lambda)\otimes L(\mu))
\oplus\Pi(Z(\lambda)\otimes L(p-1-\mu)).
$$
\end{theorem}
\begin{proof}
The operators $h,q_+$ preserve the two spans
$$
\operatorname{span}\{v_0,\ldots,v_{2\mu}\},\qquad
\operatorname{span}\{v_{2\mu+1},\ldots,v_{2p-1}\}
$$
in $Z(\mu)$, because $q_+v_{2\mu+1}=0$.
The first has the same $h,q_+$ actions as $L(\mu)|_B$. The second is identified with
$\Pi L(p-1-\mu)|_B$ by $\pi u_i\mapsto(-1)^iv_{2\mu+1+i}$.
The highest weights are equal in $\kk$, since
$\mu-(2\mu+1)=p-1-\mu$, and both highest vectors are odd.
For $q_+$, the two computations are
$$
\begin{aligned}
q_+(\pi u_{2r})&=r\pi u_{2r-1},&
q_+v_{2\mu+1+2r}&=-r v_{2\mu+2r},\\
q_+(\pi u_{2r+1})&=(\mu+r+1)\pi u_{2r},&
q_+(-v_{2\mu+2+2r})&=(\mu+r+1)v_{2\mu+1+2r}.
\end{aligned}
$$
Thus $Z(\mu)|_B\cong L(\mu)|_B\oplus\Pi L(p-1-\mu)|_B$.
Lemma~\ref{lem:tensoridentity} now gives
$$
\begin{aligned}
Z(\lambda)\otimes Z(\mu)
&\cong A\otimes_B(\kk_\lambda\otimes Z(\mu)|_B)\\
&\cong A\otimes_B(\kk_\lambda\otimes L(\mu)|_B)
\oplus\Pi\bigl(A\otimes_B(\kk_\lambda\otimes L(p-1-\mu)|_B)\bigr)\\
&\cong Z(\lambda)\otimes L(\mu)
\oplus\Pi\bigl(Z(\lambda)\otimes L(p-1-\mu)\bigr).
\end{aligned}
$$
In the second line we use
$a\otimes\pi u\mapsto(-1)^{|a|}\pi(a\otimes u)$.
\end{proof}

\begin{corollary}\label{cor:projective-rest}
For $0\le\lambda,\mu<p$, we have
$$
\begin{aligned}
P(\lambda)\otimes Z(\mu)
&\cong(P(\lambda)\otimes L(\mu))
\oplus\Pi(P(\lambda)\otimes L(p-1-\mu)),\\
P(\lambda)\otimes P(\mu)
&\cong(P(\lambda)\otimes Z(\mu))^{\oplus2}.
\end{aligned}
$$
\end{corollary}
\begin{proof}
Tensoring the two exact sequences from Section~\ref{sec:modules} with
$P(\lambda)$ gives
$$
\begin{aligned}
0&\longrightarrow\Pi(P(\lambda)\otimes L(p-1-\mu))
\longrightarrow P(\lambda)\otimes Z(\mu)
\longrightarrow P(\lambda)\otimes L(\mu)\longrightarrow0,\\
0&\longrightarrow\Pi(P(\lambda)\otimes Z(p-1-\mu))
\longrightarrow P(\lambda)\otimes P(\mu)
\longrightarrow P(\lambda)\otimes Z(\mu)\longrightarrow0.
\end{aligned}
$$
Both quotients are projective by Proposition~\ref{prop:projective},
so both sequences split. The first gives the first formula. The second gives
$$
P(\lambda)\otimes P(\mu)
\cong\Pi(P(\lambda)\otimes Z(p-1-\mu))\oplus(P(\lambda)\otimes Z(\mu)).
$$
Using the first formula with $p-1-\mu$ in place of $\mu$, we obtain
$$
\begin{aligned}
\Pi(P(\lambda)\otimes Z(p-1-\mu))
&\cong\Pi(P(\lambda)\otimes L(p-1-\mu))\oplus(P(\lambda)\otimes L(\mu))\\
&\cong P(\lambda)\otimes Z(\mu).
\end{aligned}
$$
This proves the second formula.
\end{proof}

\begin{corollary}\label{cor:tensorclosure}
Finite direct sums of $L(j),Z(j),P(j)$ and their parity changes, $0\le j<p$,
are closed under tensor products.
\end{corollary}
\begin{proof}
The products with a simple factor follow from Theorem~\ref{thm:general}
and Proposition~\ref{prop:projective}.
The remaining pairs follow from Theorem~\ref{thm:ZZ} and
Corollary~\ref{cor:projective-rest}.
Tensor products distribute over direct sums and commute with parity change.
\end{proof}

\section{Green subrings}\label{sec:ring}

Use the split Green ring and notation $[M],x,t$ from Section~\ref{sec:general}.
We now give a presentation of the subring generated by $x$ and $t$.
The split ring records direct summands. In particular, the nonsplit
sequence in Lemma~\ref{lem:Z} does not give the relation
$[Z(j)]=[L(j)]+[\Pi L(p-1-j)]$.
We consider the subgroup
$$
\mathcal R=\bigoplus_{j=0}^{p-1}
\bigl(\mathbb Z[L(j)]\oplus\mathbb Z[\Pi L(j)]
\oplus\mathbb Z[P(j)]\oplus\mathbb Z[\Pi P(j)]\bigr).
$$
Define $F_{-1}(y)=0$, $F_0(y)=1$, and
$F_{r+1}(y)=yF_r(y)-F_{r-1}(y)$ for $r\ge0$.

\begin{theorem}\label{thm:ring}
The subgroup $\mathcal R$ is a subring, with presentation
$$
\mathcal R\cong
\frac{\mathbb Z[t,x]}
{\left(t^2-1,\ (x+t)F_{p-1}(x-t)
\bigl(F_p(x-t)-F_{p-2}(x-t)-2\bigr)\right)}.
$$
The map sends $x$ to $[L(1)]$ and $t$ to $[\Pi L(0)]$.
The additive group has rank $4p$. For $0\le j,r<p$,
$$
\begin{aligned}
{}[L(j)]&=F_j(x-t)+tF_{j-1}(x-t),\\
[P(p-1-r)]&=t(x+t)F_{p-1}(x-t)
\bigl(F_r(x-t)-tF_{r-1}(x-t)\bigr).
\end{aligned}
$$
\end{theorem}
\begin{proof}
For $1\le j\le p-2$, Theorem~\ref{thm:fundamental} gives
$[L(j+1)]=(x-t)[L(j)]-[L(j-1)]$, with initial values $1,x$.
Induction gives the first class formula.
For $V\otimes L(p-1)$, the same theorem gives
$$
t[P(p-1)]=x[L(p-1)]-[L(p-2)]=(x+t)F_{p-1}(x-t).
$$
Corollary~\ref{cor:VP} gives
$$
\begin{aligned}
{}[P(p-2)]&=(x-2t)[P(p-1)],\\
[P(j-1)]&=(x-t)[P(j)]-[P(j+1)]\quad(1\le j\le p-2).
\end{aligned}
$$
These initial values and the recurrence for $F_r$ prove the second class formula.
For $V\otimes P(0)$, Corollary~\ref{cor:VP} gives
$$
\begin{aligned}
0&=x[P(0)]-[P(1)]-2[P(p-1)]\\
&=\bigl(F_p(x-t)-F_{p-2}(x-t)-2\bigr)[P(p-1)].
\end{aligned}
$$
Replacing $[P(p-1)]$ by its polynomial and multiplying by $t$ proves the stated relation.

Theorem~\ref{thm:fundamental} and Corollary~\ref{cor:VP} give
$x\mathcal R,t\mathcal R\subseteq\mathcal R$.
Every class defining $\mathcal R$ is a polynomial in $x,t$.
Thus $\mathcal R$ is a subring and the displayed map is onto.
Over $\mathbb Z[t]/(t^2-1)$, the defining relation is monic of degree
$2p$ in $x$. Division by this polynomial gives the basis
$1,x,\ldots,x^{2p-1}$ over $\mathbb Z[t]/(t^2-1)$.
The source is therefore free abelian of rank $4p$.
The distinct indecomposable classes defining $\mathcal R$ give the same
rank for the target. A surjection between free abelian groups of equal
finite rank is an isomorphism.
\end{proof}

\begin{corollary}\label{cor:rank-six-p}
The subgroup
$$
\mathcal R\oplus\bigoplus_{j=0}^{p-1}
\bigl(\mathbb Z[Z(j)]\oplus\mathbb Z[\Pi Z(j)]\bigr)
$$
is a subring of additive rank $6p$.
\end{corollary}
\begin{proof}
Closure follows from Corollary~\ref{cor:tensorclosure}.
The dimensions $2j+1$, $2p$, and $4p$ distinguish the simple, baby Verma,
and projective families. Their heads distinguish the label and parity within each family.
Thus their $6p$ classes are independent.
\end{proof}

\begin{corollary}\label{cor:projective-quotient}
The quotient by the ideal generated by projective classes is
$$
\mathcal R/\bigl([P(0)],\ldots,[P(p-1)]\bigr)
\cong\frac{\mathbb Z[t,x]}
{\bigl(t^2-1,\ (x+t)F_{p-1}(x-t)\bigr)}.
$$
Its additive rank is $2p$.
\end{corollary}
\begin{proof}
Every $[P(j)]$ is a polynomial multiple of $[P(p-1)]$, and
$[P(p-1)]=t(x+t)F_{p-1}(x-t)$.
Since $t$ is a unit, the projective ideal is generated by $(x+t)F_{p-1}(x-t)$.
The degree-$2p$ relation is a multiple of this polynomial.
The quotient therefore has the stated presentation.
Its remaining relation is monic of degree $p$ in $x$, so
$1,t,x,tx,\ldots,x^{p-1},tx^{p-1}$ is an integer basis.
\end{proof}

The quotient sets projective classes equal to zero. It cannot be used
to count invariant dimensions, since $P(0)$ contains an invariant line.

This quotient can also be described using the ring $K_p$ of
Coulembier, Etingof, and Ostrik \cite[Section~5.2]{CEO}. Put
$B_j=t^j[L(j)]$ in the quotient. Then $B_0=1$,
$B_1B_j=B_{j-1}+B_j+B_{j+1}$ for $1\le j\le p-2$, and
$B_1B_{p-1}=B_{p-2}$, by Theorem~\ref{thm:fundamental}.
These are the defining multiplication rules of $K_p$. The classes
$B_j,tB_j$ form an integer basis, so the quotient is isomorphic to
$K_p\otimes_{\mathbb Z}\mathbb Z[t]/(t^2-1)$ as a based ring.
This identifies the stated bases and their multiplication; it does not
assert an equivalence of tensor categories.

\section{Comparison with characteristic zero}\label{sec:classical}

We first work with the complex Lie superalgebra $\osp(1|2)_{\mathbb C}$.
Its even part is $\mathfrak{sl}_2(\mathbb C)$, and its odd part is
$\mathbb Cq_+\oplus\mathbb Cq_-$.
Let $L_{\mathbb C}(j)$ be the simple module with an even highest vector
of weight $j$. Its even and odd dimensions are $j+1$ and $j$.
Choose the basis $v_i=q_-^iv_0$, $0\le i\le2j$.
Then $v_i$ has weight $j-i$ and parity $i$ modulo $2$.
Every finite-dimensional supermodule is a direct sum of simple
supermodules \cite[Section~5.5]{KKO}; see also \cite[Section~2.5]{EAS}.

\begin{proposition}\label{prop:classical-tensor}
For nonnegative integers $\lambda,\mu$,
$$
L_{\mathbb C}(\lambda)\otimes L_{\mathbb C}(\mu)
\cong\bigoplus_{j=|\lambda-\mu|}^{\lambda+\mu}
\Pi^{\lambda+\mu-j}L_{\mathbb C}(j).
$$
\end{proposition}
The tensor decomposition is given in \cite[Section~2, (4)]{Rasmussen}.
The convention there uses spin $\lambda/2$ for our label $\lambda$.
To check parity in our convention, the tensor vector $v_a\otimes v_b$
has weight $\lambda+\mu-a-b$ and parity $a+b$ modulo $2$.
Thus every vector of weight $j$ has parity $\lambda+\mu-j$ modulo $2$,
which gives the displayed parity of the highest vector in each summand.

For the ordinary Lie algebra $\mathfrak{sl}_2(\mathbb C)$, let $V_d$
be the simple module of highest weight $d$, and put $V_{-1}=0$.
Retaining only the actions of $e,h,f$ gives
$$
L_{\mathbb C}(j)|_{\mathfrak{sl}_2}
\cong(V_j\text{ in even degree})\oplus(V_{j-1}\text{ in odd degree}).
$$
Indeed, the even basis vectors have weights $j,j-2,\ldots,-j$,
and the odd basis vectors have weights $j-1,j-3,\ldots,1-j$.
The usual $\mathfrak{sl}_2$ tensor formula also gives
$$
V_{2\lambda}\otimes V_{2\mu}
\cong\bigoplus_{j=|\lambda-\mu|}^{\lambda+\mu}V_{2j}.
$$
It has the same multiplicities as Proposition~\ref{prop:classical-tensor}
after parity is omitted \cite[Section~2, (5)]{Rasmussen}.

Put $V_{\mathbb C}=L_{\mathbb C}(1)$ and $W_{\mathbb C}=\Pi V_{\mathbb C}$.
For $j\ge1$, tensoring $L_{\mathbb C}(j)$ with $V_{\mathbb C}$ gives
$L_{\mathbb C}(j-1)$, $\Pi L_{\mathbb C}(j)$, and $L_{\mathbb C}(j+1)$.
Tensoring $L_{\mathbb C}(0)$ gives only $L_{\mathbb C}(1)$.
Induction on $n$ therefore gives
$$
\Pi^\epsilon L_{\mathbb C}(j)\text{ occurs in }V_{\mathbb C}^{\otimes n}
\quad\Longrightarrow\quad \epsilon\equiv n-j\pmod2.
$$
Since $W_{\mathbb C}^{\otimes n}\cong\Pi^nV_{\mathbb C}^{\otimes n}$,
every trivial summand of $W_{\mathbb C}^{\otimes n}$ is even.

The characteristic-zero split Green ring is
$\mathbb Z[t,x]/(t^2-1)$, where
$t=[\Pi L_{\mathbb C}(0)]$ and $x=[V_{\mathbb C}]$.
The tensor rule gives
$$
[L_{\mathbb C}(j)]=F_j(x-t)+tF_{j-1}(x-t)\qquad(j\ge0).
$$
These polynomials are monic of degree $j$ in $x$.
The simple classes and their parity changes form a $\mathbb Z$-basis,
so this ring has infinite rank, whereas the restricted subring
$\mathcal R$ has rank $4p$.

\begin{proposition}\label{prop:classical-invariants}
Put
$$
R_n=\dim_{\mathbb C}(W_{\mathbb C}^{\otimes n})^{\osp(1|2)},
\qquad R(z)=\sum_{n\ge0}R_nz^n.
$$
Then
$$
R(z)=\frac2{1+z+\sqrt{(1+z)(1-3z)}}.
$$
The square root denotes the formal power series with constant term $1$.
\end{proposition}
\begin{proof}
The tensor rule identifies $R_n$ with paths from $0$ to $0$ in $n$ steps,
using steps $+1,0,-1$, staying at nonnegative heights, and having no
horizontal step at height $0$. These are Riordan paths
\cite[Section~2]{CDY}.
Let $M(z)$ count the corresponding paths when horizontal steps at
height $0$ are allowed. Decomposing at the first step and first return gives
$$
M(z)=1+zM(z)+z^2M(z)^2.
$$
A nonempty Riordan path starts with an upward step. The part before
its first return to $0$ is a path counted by $M(z)$, shifted up by one;
the remaining part is another Riordan path. Therefore
$$
R(z)=1+z^2M(z)R(z).
$$
Solving the quadratic for the branch with $M(0)=1$ gives
$$
z^2M(z)=\frac{1-z-\sqrt{(1+z)(1-3z)}}2.
$$
Substitution yields the stated formula; see also
\cite[Section~6.1]{Bernhart}.
\end{proof}

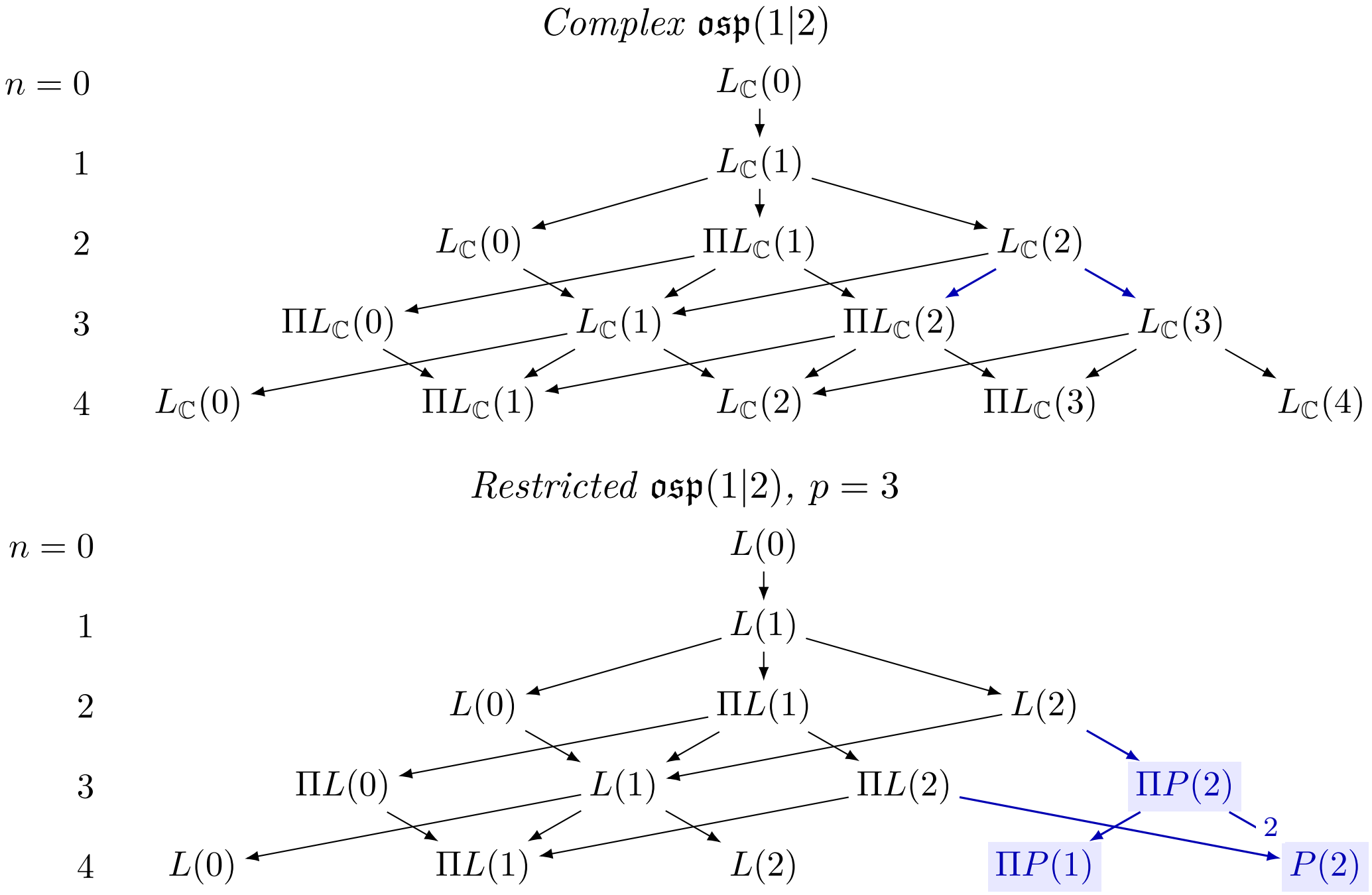
\begin{figure}[!t]
\centering
\textit{Complex $\osp(1|2)$}\par\smallskip
\begin{tikzpicture}[x=1cm,y=1cm,every node/.style={font=\small,text=black,fill=white,inner sep=2pt},every path/.style={thin,black,-{Latex[length=1.4mm]}}]
\node (c00) at (5.6,0) {$L_{\mathbb C}(0)$};
\node[anchor=east] at (-1.0,0.0) {$n=0$};
\node (c10) at (5.6,-0.8) {$L_{\mathbb C}(1)$};
\node[anchor=east] at (-1.0,-0.8) {$1$};
\node (c20) at (2.8,-1.6) {$L_{\mathbb C}(0)$};
\node (c21) at (5.6,-1.6) {$\Pi L_{\mathbb C}(1)$};
\node (c22) at (8.4,-1.6) {$L_{\mathbb C}(2)$};
\node[anchor=east] at (-1.0,-1.6) {$2$};
\node (c30) at (1.4,-2.4) {$\Pi L_{\mathbb C}(0)$};
\node (c31) at (4.2,-2.4) {$L_{\mathbb C}(1)$};
\node (c32) at (7,-2.4) {$\Pi L_{\mathbb C}(2)$};
\node (c33) at (9.8,-2.4) {$L_{\mathbb C}(3)$};
\node[anchor=east] at (-1.0,-2.4) {$3$};
\node (c40) at (0,-3.2) {$L_{\mathbb C}(0)$};
\node (c41) at (2.8,-3.2) {$\Pi L_{\mathbb C}(1)$};
\node (c42) at (5.6,-3.2) {$L_{\mathbb C}(2)$};
\node (c43) at (8.4,-3.2) {$\Pi L_{\mathbb C}(3)$};
\node (c44) at (11.2,-3.2) {$L_{\mathbb C}(4)$};
\node[anchor=east] at (-1.0,-3.2) {$4$};
\draw (c00) -- (c10);
\draw (c10) -- (c20);
\draw (c10) -- (c21);
\draw (c10) -- (c22);
\draw (c20) -- (c31);
\draw (c21) -- (c30);
\draw (c21) -- (c31);
\draw (c21) -- (c32);
\draw (c22) -- (c31);
\draw[blue!70!black,semithick] (c22) -- (c32);
\draw[blue!70!black,semithick] (c22) -- (c33);
\draw (c30) -- (c41);
\draw (c31) -- (c40);
\draw (c31) -- (c41);
\draw (c31) -- (c42);
\draw (c32) -- (c41);
\draw (c32) -- (c42);
\draw (c32) -- (c43);
\draw (c33) -- (c42);
\draw (c33) -- (c43);
\draw (c33) -- (c44);
\end{tikzpicture}\par\medskip
\textit{Restricted $\osp(1|2)$, $p=3$}\par\smallskip
\begin{tikzpicture}[x=1cm,y=1cm,every node/.style={font=\small,text=black,fill=white,inner sep=2pt},every path/.style={thin,black,-{Latex[length=1.4mm]}}]
\node (m00) at (5.6,0) {$L(0)$};
\node[anchor=east] at (-1.0,0.0) {$n=0$};
\node (m10) at (5.6,-0.8) {$L(1)$};
\node[anchor=east] at (-1.0,-0.8) {$1$};
\node (m20) at (2.8,-1.6) {$L(0)$};
\node (m21) at (5.6,-1.6) {$\Pi L(1)$};
\node (m22) at (8.4,-1.6) {$L(2)$};
\node[anchor=east] at (-1.0,-1.6) {$2$};
\node (m30) at (1.4,-2.4) {$\Pi L(0)$};
\node (m31) at (4.2,-2.4) {$L(1)$};
\node (m32) at (7,-2.4) {$\Pi L(2)$};
\node[fill=blue!9,text=blue!70!black] (m33) at (9.8,-2.4) {$\Pi P(2)$};
\node[anchor=east] at (-1.0,-2.4) {$3$};
\node (m40) at (0,-3.2) {$L(0)$};
\node (m41) at (2.8,-3.2) {$\Pi L(1)$};
\node (m42) at (5.6,-3.2) {$L(2)$};
\node[fill=blue!9,text=blue!70!black] (m43) at (8.4,-3.2) {$\Pi P(1)$};
\node[fill=blue!9,text=blue!70!black] (m44) at (11.2,-3.2) {$P(2)$};
\node[anchor=east] at (-1.0,-3.2) {$4$};
\draw (m00) -- (m10);
\draw (m10) -- (m20);
\draw (m10) -- (m21);
\draw (m10) -- (m22);
\draw (m20) -- (m31);
\draw (m21) -- (m30);
\draw (m21) -- (m31);
\draw (m21) -- (m32);
\draw (m22) -- (m31);
\draw[blue!70!black,semithick] (m22) -- (m33);
\draw (m30) -- (m41);
\draw (m31) -- (m40);
\draw (m31) -- (m41);
\draw (m31) -- (m42);
\draw (m32) -- (m41);
\draw[blue!70!black,semithick] (m32) -- (m44);
\draw[blue!70!black,semithick] (m33) -- (m43);
\draw[blue!70!black,semithick] (m33) -- node[right,font=\scriptsize,text=blue!70!black] {$2$} (m44);
\end{tikzpicture}\par\medskip
\caption{Bratteli diagrams for tensoring by $V_{\mathbb C}$ and $V$.
The upper diagram is obtained from the known tensor-product rule
for complex $\osp(1|2)$
\cite[Section~2, equation~(4)]{Rasmussen},
with parity as in Proposition~\ref{prop:classical-tensor}. See also \cite[Figure~1]{CFV} for the characteristic-zero diagram
through tensor degree three.
The blue arrows at degree $3$ compare
$L_{\mathbb C}(2)\to L_{\mathbb C}(3),\Pi L_{\mathbb C}(2)$ with
$L(2)\to\Pi P(2)$ for $p=3$.
The projective modules and arrows to them are blue.}
\label{fig:bratteli}
\end{figure}

Return to characteristic $p>2$ and $V=L(1)$.
For $n<p$, the summands of $V^{\otimes n}$ have the same labels,
parities, and multiplicities as in characteristic zero.
The first change occurs in degree $p$.
There is only one path from label $0$ to label $p-1$ in $p-1$ steps:
$0,1,\ldots,p-1$. Tensoring its last summand gives
$$
\begin{aligned}
V_{\mathbb C}\otimes L_{\mathbb C}(p-1)
&\cong L_{\mathbb C}(p)\oplus\Pi L_{\mathbb C}(p-1)\oplus L_{\mathbb C}(p-2),\\
V\otimes L(p-1)&\cong\Pi P(p-1)\oplus L(p-2).
\end{aligned}
$$
The first two complex summands have dimensions $2p+1$ and $2p-1$.
Their sum is $4p$, the dimension of the indecomposable module $P(p-1)$.
Figure~\ref{fig:bratteli} shows the summands in tensor degrees
$0,1,2,3,4$, with $p=3$ in the lower diagram.
An arrow $M\to N$ labelled $a$ means that $N$ occurs $a$ times
in $V\otimes M$; an unlabelled arrow has $a=1$.
The multiplicity of $N$ in degree $n$ is the sum of the products
of arrow labels along paths from $L(0)$ to $N$.
For $W^{\otimes n}$, replace each module $M$ in degree $n$ by $\Pi^nM$.

\section{Odd invariant vectors}\label{sec:odd}

Let $\kk$ have characteristic $p>2$, where $p$ is any odd prime, and put $W=\Pi V$.
For an $A$-module $M$, its invariant subspace is
$$
M^\g=\{m\in M:xm=0\text{ for every }x\in\g\}
=\{m\in M:q_+m=q_-m=0\}.
$$
The second equality follows from
$h=q_+q_-+q_-q_+$, $e=q_+^2$, and $f=-q_-^2$.
Its even and odd subspaces are $(M^\g)_{\bar0}=M^\g\cap M_{\bar0}$
and $(M^\g)_{\bar1}=M^\g\cap M_{\bar1}$.
Every nonzero homogeneous invariant vector spans a trivial simple submodule,
so it belongs to the socle. The socle formulas give
$$
L(j)^\g=P(j)^\g=0\quad(1\le j<p),\qquad
L(0)^\g\cong P(0)^\g\cong L(0).
$$
Thus $L(0)$ and $P(0)$ each have one even invariant line and no odd
invariant vector. Applying $\Pi$ changes that line to an odd line.
The line in $P(0)$ contributes to the invariant subspace even though
it is not a direct summand of $P(0)$.

\begin{theorem}\label{thm:firstodd}
For every odd prime $p$,
$$
\dim((W^{\otimes n})^\g)_{\bar1}=0\quad(0\le n<3p-1),
\qquad \dim((W^{\otimes(3p-1)})^\g)_{\bar1}=2.
$$
\end{theorem}
\begin{proof}
Follow a path of summands $\Pi^\epsilon L(j)$ or $\Pi^\epsilon P(j)$
in successive tensor powers of $V$.
If an edge changes the label from $j$ to $k$ and adds a parity shift $r$,
then $\epsilon-n+j$ changes by $r-1+k-j$.
For an upward step, a downward step, and a horizontal step, this change is
$0-1+1=0$, $0-1-1=-2$, and $1-1+0=0$, respectively.
For $L(p-1)\to\Pi P(p-1)$ it is also $1-1+0=0$.
The only arrow for which the change is odd is $P(0)\to P(p-1)$:
$$
V\otimes P(0)\cong P(1)\oplus P(p-1)^{\oplus2},
\qquad 0-1+(p-1)-0=p-2\equiv1\pmod2.
$$
An invariant line comes from a summand with label $0$.
Its parity in $W^{\otimes n}\cong\Pi^nV^{\otimes n}$ is $\epsilon+n$.
Since $\epsilon+n\equiv\epsilon-n$ modulo $2$, this line is odd
exactly when the path has used $P(0)\to P(p-1)$ an odd number of times.

A path first reaches a projective summand through
$L(p-1)\to\Pi P(p-1)$, no earlier than degree $p$.
It then needs at least $p-1$ downward steps to reach label $0$.
Every use of $P(0)\to P(p-1)$ and return to $P(0)$ needs at least
$1+(p-1)=p$ further steps.
Thus a path ending at label $0$ and using that arrow $k\ge1$ times has length
$$
n\ge p+(p-1)+kp=2p-1+kp.
$$
For $k=1$, equality is attained by concatenating the three paths
$$
\begin{aligned}
&L(0)\to L(1)\to\cdots\to L(p-1)\to\Pi P(p-1),\\
&\Pi P(p-1)\to\Pi P(p-2)\to\cdots\to\Pi P(0),\\
&\Pi P(0)\xrightarrow{2}\Pi P(p-1)\to\Pi P(p-2)\to\cdots\to\Pi P(0).
\end{aligned}
$$
Their combined length is $3p-1$.
Equality forces the first $p-1$ steps to increase the label by one.
The next step is $L(p-1)\to\Pi P(p-1)$. After each visit to label
$p-1$ in a projective summand, the label must decrease by one at each
step until it reaches $0$.
Hence these are the only possible labels at that length.
Every displayed arrow has multiplicity $1$, except
$P(0)\to P(p-1)$, which has multiplicity $2$.
The two resulting copies of $\Pi P(0)$ give two odd invariant lines,
because $3p-1$ is even.
\end{proof}

Use the basis $w_i=\pi x_i$ of $W$.
Then $|w_0|=|w_2|=1$, $|w_1|=0$, and
$$
\begin{aligned}
(hw_0,hw_1,hw_2)&=(w_0,0,-w_2),\\
(q_-w_0,q_-w_1,q_-w_2)&=(-w_1,-w_2,0),\\
(q_+w_0,q_+w_1,q_+w_2)&=(0,-w_0,w_1).
\end{aligned}
$$
The integer weight of $w_{i_1}\otimes\cdots\otimes w_{i_n}$ is
$(1-i_1)+\cdots+(1-i_n)$.
Its $h$-eigenvalue is this integer reduced modulo $p$.
Different integer weights can therefore have the same $h$-eigenvalue.

\begin{theorem}\label{thm:explicit}
Let $N=3p-1$. A basis of $((W^{\otimes N})^\g)_{\bar1}$ is
$$
\Omega_+=q_-^{2p-1}(w_0^{\otimes N}),\qquad
\Omega_-=q_+^{2p-1}(w_2^{\otimes N}).
$$
Their integer weights are $p$ and $-p$. Moreover,
$$
\Omega_+=(p-1)!
\sum_{\substack{S\subseteq\{1,\ldots,N\}\\|S|=p-1}}
\ \sum_{j\notin S}(-1)^j
\bigotimes_{i=1}^N
\begin{cases}
w_2&i\in S,\\w_1&i=j,\\w_0&i\notin S\cup\{j\}.
\end{cases}
$$
\end{theorem}
\begin{proof}
For a highest vector $u$ of weight $\nu$, induction using
$q_+q_-=h-q_-q_+$ and $[h,q_-]=-q_-$ gives
$q_+q_-^{2r+1}u=(\nu-r)q_-^{2r}u$.
Take $u=w_0^{\otimes N}$, whose weight in $\kk$ is $p-1$.
Then
$$
q_+\Omega_+=((p-1)-(p-1))q_-^{2p-2}u=0,
\qquad q_-\Omega_+=q_-^{2p}u=(-f)^pu=0.
$$
The second equality uses $f^p=0$ on every $A$-module.
The parity of $\Omega_+$ is $N+2p-1\equiv1$ modulo $2$,
and its integer weight is $N-(2p-1)=p$.

For homogeneous vectors $v,w$, the two mixed terms cancel, giving
$q_-^2(v\otimes w)=q_-^2v\otimes w+v\otimes q_-^2w$.
Thus $q_-^2$ on $W^{\otimes N}$ is the sum of the commuting even
operators that apply $q_-^2$ to one tensor factor.
We have $q_-^2w_0=w_2$ and $(q_-^2)^2w_0=0$.
It follows that $(q_-^2)^{p-1}u$ replaces $w_0$ by $w_2$ at
$p-1$ distinct positions. Each set of positions occurs in $(p-1)!$ orders.
All factors are still odd. One further $q_-$ at a position $j\notin S$
therefore has tensor sign $(-1)^{j-1}$ and coefficient $-1$ from
$q_-w_0=-w_1$. Their product is $(-1)^j$.
This proves the displayed expansion.
Each pair $(S,j)$ gives a different tensor word, and $(p-1)!\ne0$ in $\kk$.
Hence $\Omega_+\ne0$.

The even invertible linear map $s(w_0)=w_2$, $s(w_1)=w_1$, $s(w_2)=-w_0$
satisfies $sq_+=q_-s$ and $sq_-=-q_+s$ by the displayed basis actions.
Since $s$ is even, its tensor power satisfies
$$
s^{\otimes N}q_+=q_-s^{\otimes N},\qquad
s^{\otimes N}q_-=-q_+s^{\otimes N},\qquad
s^{\otimes N}\Omega_+=-\Omega_-.
$$
These equalities show that $\Omega_-$ is nonzero, odd, and killed by both
$q_+$ and $q_-$.
Its integer weight is $-p$.
The two vectors are linear combinations of disjoint sets of tensor words,
because their integer weights differ.
They are therefore independent, even though both have $h$-eigenvalue $0$.
Theorem~\ref{thm:firstodd} gives dimension $2$, so they form a basis.
\end{proof}

Over $\mathbb C$, the same tensor expansions are nonzero, but
$h\Omega_\pm=\pm p\,\Omega_\pm\ne0$.
Thus they are not invariant in characteristic zero.

\section{Invariant dimensions}\label{sec:uniform-invariants}

We continue to allow any odd prime $p$.
For $M=L(j)$ or $P(j)$, let $m_n(M)=a+bt$ mean that $V^{\otimes n}$
contains $a$ copies of $M$ and $b$ copies of $\Pi M$ as direct summands.
Here $t$ is a formal symbol with $t^2=1$.
Set $G_M(z)=\sum_{n\ge0}m_n(M)z^n$ and
$$
I(z,t)=\sum_{n\ge0}
\left(\dim((W^{\otimes n})^\g)_{\bar0}
+t\dim((W^{\otimes n})^\g)_{\bar1}\right)z^n.
$$
All these series have coefficients in $\mathbb Z[t]/(t^2-1)$.
The integers count summands or dimensions; we do not reduce them modulo $p$.
In particular,
$$
\begin{aligned}
I(z,1)&=\sum_{n\ge0}\dim_\kk(W^{\otimes n})^\g\,z^n,\\
\frac{I(z,1)+I(z,-1)}2
&=\sum_{n\ge0}\dim((W^{\otimes n})^\g)_{\bar0}\,z^n,\\
\frac{I(z,1)-I(z,-1)}2
&=\sum_{n\ge0}\dim((W^{\otimes n})^\g)_{\bar1}\,z^n.
\end{aligned}
$$
For a series $H(z)=\sum h_nz^n$, the notation $[z^n]H(z)$ means $h_n$.
Define the polynomials
$$
D_{-1}(z)=0,\qquad D_0(z)=1,\qquad
D_{r+1}(z)=(1-z)D_r(z)-z^2D_{r-1}(z)\quad(r\ge0).
$$
Their initial values and recurrence give $D_r(z)=z^rF_r(z^{-1}-1)$ for $r\ge0$.

\begin{theorem}\label{thm:uniform-gf}
For every odd prime $p$,
$$
I(z,t)=\frac{D_{p-1}(z)+zD_{p-2}(z)}{(1+z)D_{p-1}(z)}
+\frac{z^{2p-1}}{(1+z)D_{p-1}(z)
(D_p(z)-z^2D_{p-2}(z)-2tz^p)}.
$$
\end{theorem}
\begin{proof}
By Theorem~\ref{thm:fundamental},
$m_{n+1}(L(0))=m_n(L(1))$.
Multiplying by $z^{n+1}$ and summing gives
$G_{L(0)}-1=zG_{L(1)}$, since $V^{\otimes0}=L(0)$.
Applying this summation to the three simple tensor formulas gives
$$
\begin{aligned}
G_{L(0)}&=1+zG_{L(1)},\\
(1-tz)G_{L(j)}&=z(G_{L(j-1)}+G_{L(j+1)})\quad(1\le j\le p-2),\\
G_{L(p-1)}&=zG_{L(p-2)}.
\end{aligned}
$$
The last equation and the recurrence for $D_r$ imply
$$
z^rG_{L(p-1-r)}=(D_r(tz)+tzD_{r-1}(tz))G_{L(p-1)}\quad(0\le r<p).
$$
For $r=0$ this is an identity. For $r=1$ it is the last equation above,
since $D_1(tz)+tzD_0(tz)=1$.
For $1\le r\le p-2$, the equation with index $j=p-1-r$ gives the case $r+1$.
Substitute the expressions for $G_{L(0)}$ and $G_{L(1)}$ in
$G_{L(0)}=1+zG_{L(1)}$.
After multiplying by $z^{p-1}$ and using the recurrence for $D_r$, we obtain
$$
(1+tz)D_{p-1}(tz)G_{L(p-1)}=z^{p-1}.
$$
Consequently,
$$
G_{L(p-1)}=\frac{z^{p-1}}{(1+tz)D_{p-1}(tz)},\qquad
G_{L(0)}=\frac{D_{p-1}(tz)+tzD_{p-2}(tz)}{(1+tz)D_{p-1}(tz)}.
$$

For the projective summands, Corollary~\ref{cor:VP} gives the following
equations after multiplying by $z^{n+1}$ and summing over $n\ge0$:
$$
\begin{aligned}
G_{P(0)}&=zG_{P(1)},\\
(1-tz)G_{P(j)}&=z(G_{P(j-1)}+G_{P(j+1)})\quad(1\le j\le p-2),\\
(1-2tz)G_{P(p-1)}&=tzG_{L(p-1)}+zG_{P(p-2)}+2zG_{P(0)}.
\end{aligned}
$$
The term $tzG_{L(p-1)}$ comes from the summand $\Pi P(p-1)$ in
$V\otimes L(p-1)$.
The term $2zG_{P(0)}$ comes from the two copies of $P(p-1)$ in
$V\otimes P(0)$.
Starting with $G_{P(0)}=zG_{P(1)}$ and using the equations for
$1\le j\le p-2$ gives
$$
z^jG_{P(j)}=(D_j(tz)+tzD_{j-1}(tz))G_{P(0)}\quad(0\le j<p).
$$
Substitute these expressions in the equation for $G_{P(p-1)}$
and multiply by $z^{p-1}$. The coefficient multiplying $G_{P(0)}$ is
$$
\begin{aligned}
&(1-2tz)(D_{p-1}(tz)+tzD_{p-2}(tz))\\
&\qquad-z^2(D_{p-2}(tz)+tzD_{p-3}(tz))-2z^p\\
&\qquad=D_p(tz)-z^2D_{p-2}(tz)-2z^p.
\end{aligned}
$$
The right side of the equation is $tz^pG_{L(p-1)}$. Hence
$$
G_{P(0)}=
\frac{tz^{2p-1}}{(1+tz)D_{p-1}(tz)(D_p(tz)-z^2D_{p-2}(tz)-2z^p)}.
$$
Every denominator has constant term $1$, so it has a unique inverse
as a formal power series.
Only the summands $L(0),P(0),\Pi L(0),\Pi P(0)$ contribute invariant lines.
The isomorphism $W^{\otimes n}\cong\Pi^nV^{\otimes n}$ multiplies
their multiplicities in degree $n$ by $t^n$.
We must therefore replace $z$ by $tz$, leaving the symbol $t$ unchanged:
$$
I(z,t)=G_{L(0)}(tz)+G_{P(0)}(tz).
$$
Since $t^2=1$ and $p$ is odd, this substitution gives the stated formula.
\end{proof}

\begin{corollary}\label{cor:odd-gf}
The dimensions of the odd invariant subspaces satisfy
$$
\sum_{n\ge0}\dim((W^{\otimes n})^\g)_{\bar1}z^n
=\frac{2z^{3p-1}}{(1+z)^2(1-3z)D_{p-1}(z)^3}.
$$
The first three nonzero coefficients, in degrees $3p-1,3p,3p+1$, are
$2,6p-4,3p(3p-1)$.
\end{corollary}
\begin{proof}
For $r\ge1$, the recurrence for $D_r$ gives
$$
D_r^2-D_{r-1}D_{r+1}
=z^2(D_{r-1}^2-D_{r-2}D_r)=z^{2r},
$$
starting from $D_0^2-D_{-1}D_1=1$.
Also,
$$
D_p-z^2D_{p-2}=(1-z)D_{p-1}-2z^2D_{p-2}.
$$
Squaring this equality and using the preceding identity gives
$$
(D_p-z^2D_{p-2})^2-4z^{2p}=(1+z)(1-3z)D_{p-1}^2.
$$
Multiply the numerator and denominator of the second fraction in
Theorem~\ref{thm:uniform-gf} by $D_p-z^2D_{p-2}+2tz^p$.
Because $t^2=1$, its denominator becomes
$(1+z)^2(1-3z)D_{p-1}^3$.
Its numerator has coefficient $2z^{3p-1}$ multiplying $t$.
The first fraction in the theorem contains no $t$, so this proves the formula.

The recurrence for $D_r$ gives
$$
D_{p-1}=1-(p-1)z+\frac{(p-2)(p-3)}2z^2+O(z^3).
$$
Here $O(z^m)$ means terms of degree at least $m$.
Expanding the reciprocal to degree $2$ gives
$$
\frac1{(1+z)^2(1-3z)D_{p-1}^3}
=1+(3p-2)z+\frac{3p(3p-1)}2z^2+O(z^3).
$$
Multiply by $2z^{3p-1}$ to obtain the three coefficients.
\end{proof}

\begin{proposition}\label{prop:invariant-asymptotics}
Fix an odd prime $p$. For $\epsilon=0,1$,
$$
\dim((W^{\otimes n})^\g)_{\bar\epsilon}\sim\frac{3^n}{8p^3},
\qquad \dim_\kk(W^{\otimes n})^\g\sim\frac{3^n}{4p^3}
\quad(n\to\infty).
$$
Here $a_n\sim b_n$ means $a_n/b_n\to1$.
Consequently,
$$
\lim_{n\to\infty}
\frac{\dim((W^{\otimes n})^\g)_{\bar1}}
{\dim_\kk(W^{\otimes n})^\g}=\frac12.
$$
\end{proposition}
\begin{proof}
We factor the rational functions over $\mathbb C$ to estimate their
integer coefficients. In the evaluations below, $p$ is an ordinary
positive integer; it is not reduced modulo $p$.
The recurrence for $F_r$ gives
$$
F_r(2\cos\theta)=\frac{\sin((r+1)\theta)}{\sin\theta}
\quad(0<\theta<\pi).
$$
It follows that
$$
D_{p-1}(z)=\prod_{r=1}^{p-1}
\left(1-\left(1+2\cos\frac{r\pi}{p}\right)z\right).
$$
Each factor is $1-az$ with $|a|<3$.
The recurrence for $D_r$, evaluated at $z=1/3$, also gives
$$
D_r(1/3)=\frac{r+1}{3^r},\qquad
\left.(1+z)D_{p-1}(z)\right|_{z=1/3}=\frac{4p}{3^p}\ne0.
$$
The series for odd invariant dimensions is given in
Corollary~\ref{cor:odd-gf}. The series for even invariant dimensions is
$$
\frac{I(z,1)+I(z,-1)}2
=\frac{D_{p-1}+zD_{p-2}}{(1+z)D_{p-1}}
+\frac{z^{2p-1}(D_p-z^2D_{p-2})}
{(1+z)^2(1-3z)D_{p-1}^3}.
$$
Each of these two series is a rational function whose denominator has
one factor $1-3z$, and all other factors have the form $1-az$ with $|a|<3$.
The coefficient $c$ of $(1-3z)^{-1}$ is obtained by multiplying
the series by $1-3z$ and setting $z=1/3$.
For the series of odd invariant dimensions this gives
$$
c=\left.\frac{2z^{3p-1}}{(1+z)^2D_{p-1}(z)^3}\right|_{z=1/3}
=\frac1{8p^3}.
$$
For the series of even invariant dimensions, the first fraction
contributes zero after multiplication by $1-3z$, because its denominator
is nonzero at $1/3$.
Since
$$
D_p(1/3)-\frac19D_{p-2}(1/3)=\frac2{3^p},
$$
the second fraction gives
$$
c=\left.\frac{z^{2p-1}(D_p-z^2D_{p-2})}
{(1+z)^2D_{p-1}^3}\right|_{z=1/3}
=\frac1{8p^3}.
$$
By partial fractions, apart from finitely many coefficients,
the remaining contribution is a sum of polynomial multiples of
$a^n$ with $|a|<3$. It is therefore $o(3^n)$.
The two evaluations give the stated parity estimates.
Adding the dimensions and taking their ratio gives the remaining claims.
\end{proof}

We next compare the invariant dimensions with $R_n$ from
Proposition~\ref{prop:classical-invariants}.
Every invariant vector in $W_{\mathbb C}^{\otimes n}$ is even.

\begin{corollary}\label{cor:first-classical-differences}
For every odd prime $p$,
$$
\begin{aligned}
\dim_\kk(W^{\otimes n})^\g&=R_n&&(0\le n<3p-1),\\
\dim_\kk(W^{\otimes(3p-1)})^\g&=R_{3p-1}+2,\\
\dim((W^{\otimes n})^\g)_{\bar0}&=R_n&&(0\le n<4p-1),\\
\dim((W^{\otimes(4p-1)})^\g)_{\bar0}&=R_{4p-1}+3.
\end{aligned}
$$
Moreover, $\dim((W^{\otimes n})^\g)_{\bar0}\ge R_n$ for every $n$.
\end{corollary}
\begin{proof}
In $\mathbb Q[[z]]$, put
$$
\alpha=\frac{1-z+\sqrt{(1+z)(1-3z)}}2,
\qquad\beta=\frac{1-z-\sqrt{(1+z)(1-3z)}}2.
$$
Then $\alpha+\beta=1-z$, $\alpha\beta=z^2$,
$\alpha=1+O(z)$, and $\beta=z^2+O(z^3)$.
The recurrence and initial values for $D_r$ give
$$
D_r=\frac{\alpha^{r+1}-\beta^{r+1}}{\alpha-\beta},
\qquad D_p-z^2D_{p-2}=\alpha^p+\beta^p,
\qquad R(z)=\frac{1+z/\alpha}{1+z}.
$$
Since $D_{p-1}-\alpha D_{p-2}=\beta^{p-1}$, we have
$$
R(z)-\frac{D_{p-1}+zD_{p-2}}{(1+z)D_{p-1}}
=\frac{z^{2p-1}}{(1+z)D_{p-1}\alpha^p}.
$$
Subtract this expression from the second fraction of
$I(z,1)$ and from the second fraction of
$\frac12(I(z,1)+I(z,-1))$, respectively. This gives
$$
\begin{aligned}
I(z,1)-R(z)
&=\frac{z^{2p-1}(2z^p-\beta^p)}
{(1+z)D_{p-1}\alpha^p(\alpha^p+\beta^p-2z^p)}\\
&=2z^{3p-1}+O(z^{3p}),\\
\frac{I(z,1)+I(z,-1)}2-R(z)
&=\frac{z^{2p-1}(3z^{2p}-\beta^{2p})}
{(1+z)D_{p-1}\alpha^p((\alpha^p+\beta^p)^2-4z^{2p})}\\
&=3z^{4p-1}+O(z^{4p}).
\end{aligned}
$$
Both denominators have constant term $1$.
Since $\beta^p$ begins in degree $2p$ and $\beta^{2p}$ begins in
degree $4p$, the first nonzero terms are the ones displayed.
Comparing coefficients proves the four equalities.

For the inequality, form the integer matrix of
$$
v\longmapsto(q_+v,q_-v)
$$
on the even tensor words in $w_0,w_1,w_2$.
The target is the direct sum of two copies of the space spanned by odd tensor words.
The matrix has integer entries because the actions of $q_+,q_-$ on $W$
have coefficients $0,1,-1$, as do the tensor signs.
If its rank over $\mathbb Q$ is $r$, every minor of size $r+1$ is the
integer zero. Those minors are still zero after reduction modulo $p$,
so the rank in characteristic $p$ is at most $r$.
The number of columns does not change.
The kernel over $\mathbb Q$ has dimension $R_n$; extending to
$\mathbb C$ does not change the rank.
Thus the kernel in characteristic $p$, which is
$((W^{\otimes n})^\g)_{\bar0}$, has dimension at least $R_n$.
\end{proof}

\section{The centralizer on a tensor power}\label{sec:centralizer}

Let $\mathcal C_n=\operatorname{End}_A(W^{\otimes n})$. Thus
$\mathcal C_n$ consists of the even linear maps from $W^{\otimes n}$
to itself that commute with $q_+$ and $q_-$.
Since $W^*\cong W$ by an even map (Lemma~\ref{lem:dual}),
tensor--dual adjunction gives
$$
\mathcal C_n\cong\Hom_A(\kk,W^{\otimes 2n})
\cong\bigl((W^{\otimes 2n})^\g\bigr)_{\bar0}
$$
as vector spaces. To find $\dim_\kk\mathcal C_n$, take the coefficient
of $z^{2n}$ in the even invariant series
$\tfrac12(I(z,1)+I(z,-1))$ from Theorem~\ref{thm:uniform-gf}.
For example, when $p=3$, this coefficient in degree $8$ is $91$,
so $\dim_\kk\mathcal C_4=91$.

For every odd prime $p$, the dimension of $\mathcal C_n$ agrees with
its characteristic-zero value $R_{2n}$ for $n<2p$. The first change
occurs at $n=2p$, where
$\dim_\kk\mathcal C_{2p}=R_{4p}+3(4p-2)$.
To see this, expand the formula for the even invariant series minus
$R(z)$ in the proof of Corollary~\ref{cor:first-classical-differences}.
Its numerator is $3z^{4p-1}+O(z^{4p+1})$, and its denominator is
$1-(4p-2)z+O(z^2)$. $$
\frac{I(z,1)+I(z,-1)}2-R(z)
=3z^{4p-1}+3(4p-2)z^{4p}+O(z^{4p+1}).
$$
Since $\dim_\kk\mathcal C_n$ is the coefficient of $z^{2n}$ in the
even invariant series, the first term that changes a centralizer
dimension is the term of degree $4p$.
This dimension comparison does not decide whether the Brauer algebra
maps onto the centralizer. For $p=3$, Proposition~\ref{prop:centralizer-three}
shows that surjectivity fails already at $n=3$. For example, when $p=3$,
we obtain $\dim_\kk\mathcal C_6=R_{12}+30=4213+30=4243$.

\subsection*{A presentation from a chosen decomposition}

Fix a decomposition of $W^{\otimes n}$ into simple and projective
summands. The presentation below uses maps between these chosen
summands. Its generators therefore depend on the decomposition. For $i=(j,\epsilon)$, with $0\le j<p$ and
$\epsilon\in\{0,1\}$, write
$$
S_i=\Pi^\epsilon L(j),\qquad Q_i=\Pi^\epsilon P(j),\qquad
i'=(p-1-j,1-\epsilon).
$$
The indices $i$ and $i'$ have opposite parities, even when
$j=(p-1)/2$. Let $a_i$ be the number of copies of $S_i$ and $b_i$ the
number of copies of $Q_i$ in the chosen decomposition.
Theorem~\ref{thm:fundamental} and Corollary~\ref{cor:VP} give these
numbers by repeated tensoring with $V$ and the isomorphism
$W^{\otimes n}\cong\Pi^n V^{\otimes n}$.
Liu describes the endomorphism algebras of the underlying ordinary
projectives in \cite[Lemma~5.5]{Liu}. Here we use even maps throughout.

\begin{theorem}\label{thm:centralizer-structure}
For each $k$, let $v_k:Q_k\to S_k$ be the quotient onto its simple
head. Choose an inclusion $u_k:S_k\to Q_k$ with image $\soc Q_k$,
and put $c_k=u_kv_k$. For each pair $\{i,i'\}$, choose one index $i$.
The inclusions $u_k$ and the maps $f_1,f_2,g_1,g_2$ for each pair
can be chosen so that the following table gives bases of all the
nonzero spaces of even maps. The first four rows apply to every $k$.
$$
\begin{array}{c|c|l}
\text{source}&\text{target}&\text{basis}\\ \hline
S_k&S_k&1_{S_k}\\
S_k&Q_k&u_k\\
Q_k&S_k&v_k\\
Q_k&Q_k&1_{Q_k},\ c_k\\
Q_i&Q_{i'}&f_1,\ f_2\\
Q_{i'}&Q_i&g_1,\ g_2
\end{array}
$$
In a product the map on the right acts first. The products of
nonidentity maps are
$$
u_kv_k=c_k,\qquad v_ku_k=0,\qquad
g_s f_r=\delta_{rs}c_i,\qquad f_r g_s=\delta_{rs}c_{i'}
\quad(1\le r,s\le2).
$$
Here $\delta_{rs}=1$ if $r=s$ and $0$ otherwise.
Every other composable product of two nonidentity maps in the table is zero.

To obtain the generators of $\mathcal C_n$, choose a particular copy
$X$ of the source and a particular copy $Y$ of the target of a table
entry $h$. Project onto $X$, apply $h$, and include $Y$ back into
$W^{\otimes n}$. Take all operators obtained this way, including those
from the identity entries. They form a basis of $\mathcal C_n$.
Their product is zero unless the intermediate copies agree. When the
copies agree, compose the entries using the table. The unit is the sum
of the projections onto the individual copies. These are defining
relations for $\mathcal C_n$. In particular, each copy of $Q_k$ has
the endomorphism $c_k$, even if $a_k=0$ or $b_{k'}=0$.

Summing over all indices $i$, we obtain
$$
\dim_\kk\mathcal C_n
=\sum_i\bigl(a_i^2+2a_i b_i+2b_i^2+2b_i b_{i'}\bigr).
$$
\end{theorem}

\begin{proof}
The head and socle of $Q_k$ are both $S_k$ by
Lemma~\ref{lem:graded-socle}. Thus every map from $Q_k$ to a simple
module factors through $v_k$, and every map from a simple module into
$Q_k$ has image in $u_k(S_k)$. This gives the first three rows.
If $v_ku_k$ were nonzero, it would be an isomorphism of $S_k$, and
$S_k$ would split off $Q_k$. Since $Q_k$ is indecomposable and has
larger dimension than $S_k$, we have $v_ku_k=0$.
Thus $c_k\ne0$ and $c_k^2=0$.

Since $Q_k$ is projective, $\Hom_A(Q_k,-)$ is exact. Its dimension
on a simple module is one for $S_k$ and zero for every other simple.
Hence $\dim\Hom_A(Q_k,Q_l)=[Q_l:S_k]$. The composition factors of
$Q_l$ are two copies each of $S_l$ and $S_{l'}$. This gives the last
three rows. In particular, every endomorphism of $Q_k$ has the form
$\alpha 1_{Q_k}+\beta c_k$. It is invertible exactly when
$\alpha\ne0$, since $c_k^2=0$.

We choose bases in the two directions between $Q_i$ and $Q_{i'}$.
Use the symmetric algebra $H$ from the proof of
Lemma~\ref{lem:graded-socle}, and write $\tau$ for its symmetric
linear form. Choose orthogonal primitive idempotents $d_k$ with
$Q_k\cong Hd_k$. A map $Hd_k\to Hd_l$ is right multiplication by an
element of $d_kHd_l$. For $x\in d_kHd_l$ and $y\in d_lHd_k$, pair
$x$ with $y$ by $\tau(xy)$. This pairing is nondegenerate. Indeed,
for $x\ne0$ choose $h\in H$ with $\tau(xh)\ne0$. Then
$\tau(xd_lhd_k)=\tau(xh)$ by symmetry. The same calculation applies
in the other direction.

For $l=k$, the two basis elements are $1_{Q_k}$ and $c_k$.
If $\tau(c_k)=0$, then $c_k$ pairs to zero with both, since $c_k^2=0$.
Thus we may scale $u_k$ so that $\tau(c_k)=1$.
Choose any basis $f_1,f_2$ from $Q_i$ to $Q_{i'}$, and take its
dual basis $g_1,g_2$ in the reverse direction.
An invertible composite would make one projective a direct summand
of the other. The two projectives are indecomposable and have different
heads, so $g_s f_r$ and $f_r g_s$ are multiples of $c_i$ and $c_{i'}$,
respectively. Their $\tau$-values are both $\delta_{rs}$ by symmetry.
This gives the stated products. Also $f_r u_i=0$ and $v_{i'}f_r=0$
by the first three rows, and the same holds for $g_r$ with $i,i'$
interchanged. Together with $c_k=u_kv_k$ and $v_ku_k=0$, these
equalities give all the zero products.

An endomorphism of a direct sum is a matrix of maps between its
copies. Each matrix entry has the basis given in the table. The
multiplication rules reduce every product of generators to zero or to
one basis operator, and the unit relation expresses the unit as a sum
of basis operators. Since those operators are linearly independent,
the relations are complete. Counting the basis elements gives the
dimension formula. The last term counts maps from copies of $Q_i$ to
copies of $Q_{i'}$ for each $i$, so both directions occur in the sum.
\end{proof}

\subsection*{Generators on at most $3p$ tensor factors}

Use the even form on $W$ given by
$
(w_0,w_2)=1$, $(w_1,w_1)=1$, $(w_2,w_0)=-1,$
with all other pairings zero. The actions in Section~\ref{sec:odd}
give $(q_\pm v,w)+(-1)^{|v|}(v,q_\pm w)=0$ for homogeneous $v,w$.
The form is nondegenerate. Its evaluation and coevaluation are
$$
\operatorname{ev}(v\otimes w)=(v,w),\qquad
d=\operatorname{coev}(1)
=-w_0\otimes w_2+w_1\otimes w_1+w_2\otimes w_0.
$$
On $W^{\otimes n}$, let $e_i$ replace factors $v_i\otimes v_{i+1}$
by $(v_i,v_{i+1})d$ and act by the identity on all other factors.
Wenzl uses products of this form in the semisimple case to describe
the endomorphisms of the sum of all simple summands that already
occur in tensor degree $n-2$ \cite[Proposition~2.2]{WenzlSpin}.
\begin{corollary}\label{cor:centralizer-tower}
For $n\ge3p+1$,
$$
\mathcal C_n=\operatorname{span}_{\kk}
\{(a\otimes1_W)e_{n-1}(b\otimes1_W):a,b\in\mathcal C_{n-1}\}.
$$
Thus the generators from Theorem~\ref{thm:centralizer-structure}
in degrees at most $3p$, together with the contractions $e_i$, generate
the centralizers in all degrees. At each step we extend an operator
by the identity on the new factor.
\end{corollary}

\begin{proof}
Since $W$ is a direct summand of $W^{\otimes2}$,
$W^{\otimes m}$ is a direct summand of $W^{\otimes(m+1)}$ for $m\ge1$.
We show that every type of summand occurs by degree $3p-1$.

The only possible simple summands have the form $\Pi^jL(j)$.
Together with the two parities of each $P(j)$, these give $3p$ possible
indecomposable types. Indeed, tensoring with
$W=\Pi V$ changes the parity when the simple label changes by one
and preserves it when the label stays the same. The summand $\Pi^jL(j)$
occurs in degree $j$ by taking $L(k+1)$ at each step for $V$, then
applying $\Pi^j$. The unit also occurs in degree $2$.
Once a projective occurs, tensoring it with $W$ gives only projectives.

The first projective is $P(p-1)$ in degree $p$. For $1\le k<p$,
$W\otimes P(k)$ contains $\Pi P(k-1)$. Taking this summand
$p-1-j$ times gives $\Pi^jP(j)$ in degree $2p-1-j$.
In particular $P(0)$ occurs in degree $2p-1$. Now $W\otimes P(0)$
contains two copies of $\Pi P(p-1)$. Taking $p-1-j$ more steps
to the next smaller label gives $\Pi^{j+1}P(j)$ in degree $3p-1-j$.
Thus every summand type occurs in degree $3p-1$ and in every later degree.

Put $X=W^{\otimes(n-2)}$. When $n\ge3p+1$, every indecomposable summand of
$W^{\otimes n}$ is isomorphic to a summand of $X$. A matrix entry
from a copy $M$ to a copy $N$ therefore factors through $X$.
Explicitly, choose $i:M\to X$ and $r:X\to M$ with $ri=1_M$.
Then a map $h:M\to N$ is the composite $(hr)i$.
It follows that every endomorphism of $W^{\otimes n}$ is a sum of
maps that factor through $X$. By tensor--dual adjunction the two
maps in each such composite have the form
$$
\begin{aligned}
X\otimes W\otimes W\longrightarrow X
&:\quad (1_X\otimes\operatorname{ev})(b\otimes1_W),\\
X\longrightarrow X\otimes W\otimes W
&:\quad (a\otimes1_W)(1_X\otimes\operatorname{coev}),
\end{aligned}
$$
where $a,b\in\operatorname{End}_A(X\otimes W)=\mathcal C_{n-1}$.
Their composite is $(a\otimes1_W)e_{n-1}(b\otimes1_W)$.
\end{proof}

\subsection*{An operator outside the Brauer algebra image}

Let $s_i$ interchange adjacent homogeneous factors by
$
v\otimes w\longmapsto(-1)^{|v||w|}w\otimes v.
$
The $s_i$ and $e_i$ give the action of the Brauer algebra $B_n(-1)$
on $W^{\otimes n}$. The loop parameter is
$\operatorname{ev}(d)=-1$. Write $\rho_n$ for this action.
Each $s_i$ preserves integer weight. Each $e_i$ also preserves integer
weight, since the form pairs opposite weights and $d$ has weight zero.

\begin{proposition}\label{prop:centralizer-brauer}
For each $n\ge2p$ there is a nonzero even $A$-endomorphism of
$W^{\otimes n}$ that raises integer weight by $2p$. Thus
$\rho_n(B_n(-1))$ is a proper subalgebra of $\mathcal C_n$.
\end{proposition}
\begin{proof}
In $W^{\otimes4p}$ let $
u=(w_0\otimes w_1+w_1\otimes w_0)\otimes w_0^{\otimes(4p-2)}$,
$U=q_-^{2p-1}u.$
Applying $q_+$ to the two terms in parentheses gives
$w_0\otimes w_0$ and $-w_0\otimes w_0$. Thus $q_+u=0$.
The integer weight of $u$ is $4p-1$, so its $h$-eigenvalue is $p-1$.
The calculation in Theorem~\ref{thm:explicit} gives
$$
q_+U=((p-1)-(p-1))q_-^{2p-2}u=0,\qquad q_-U=q_-^{2p}u=0.
$$
Thus $U$ is an even invariant of integer weight $2p$ once we check
that it is nonzero.

Consider the coefficient of the word
$$
w_0\otimes w_1\otimes w_2^{\otimes(p-1)}
\otimes w_1\otimes w_0^{\otimes(3p-2)}.
$$
Only the first term of $u$ can give this word, since $q_-$ cannot send
$w_1$ to $w_0$. The operator $(q_-^2)^{p-1}$ changes the specified
$p-1$ copies of $w_0$ into $w_2$ in $(p-1)!$ orders. The last $q_-$
changes the next $w_0$ to $-w_1$. There are $p$ odd factors before
that position, so the tensor sign is also $-1$. The coefficient is
$(p-1)!\ne0$ in $\kk$.

Pair the last $2p$ factors of $U$ with the input in $W^{\otimes2p}$.
By self-duality this gives a nonzero even $A$-endomorphism.
On an input of integer weight $m$, only terms of $U$ whose last $2p$ factors have weight $-m$ can contribute. The first $2p$ factors then have weight $m+2p$. This proves the claim for $n=2p$. For $n>2p$, tensor this endomorphism with $1_{W^{\otimes(n-2p)}}$.
\end{proof}

\subsection*{The full algebra on three factors in characteristic three}

Over $\mathbb C$, Cramp\'e, Frappat, and Vinet describe the centralizer on three fundamental factors in \cite[Section~3.3]{CFV}. We now take $p=3$. Write $x=w_0$, $b=w_1$, and $y=w_2$, and use
juxtaposition for tensor products. Thus $x,y$ are odd, $b$ is even, and the coevaluation tensor is $d=bb-xy+yx$. Put
$$
T=xby+bxy+xyb-yxb-byx-ybx-2bbb.
$$
The signed interchanges $s_1,s_2$ fix $T$. To check invariance, let $R$ be the sum of the first six terms. The actions on $W$ give
$$
\begin{aligned}
q_+R&=-2(xbb+bxb+bbx)=2q_+(bbb),\\
q_-R&=-2(ybb+byb+bby)=2q_-(bbb).
\end{aligned}
$$
Hence $q_+T=q_-T=0$. This calculation also holds over $\mathbb C$.
There the degree-three invariant space is one-dimensional, and $T$
spans the super Pfaffian space of \cite[Definition~5.4 and Lemma~5.5]{LZPf}.
Benkart and Elduque give a presentation by $3$-tangles in characteristic
zero and an explicit basis on three tensor factors
\cite[Theorem~6.7 and Example~6.8]{BE}.

The algebra $B_3(-1)$ has a basis of $15$ diagrams. Each diagram is
a pairing of six positions, three inputs and three outputs. Six diagrams permute the factors. Each of the other nine contracts two inputs, inserts $d$ at two outputs, and sends the remaining input to the remaining output. To multiply diagrams, join their endpoints and
replace each closed loop by $-1$. Let $\Sigma$ be the sum of all $15$ diagrams.

\begin{proposition}\label{prop:centralizer-three}
Suppose $p=3$. Define $E(v)=\phi(v)T$, where $\phi$ has the following values on tensor words and is zero on all other words.
$$
\begin{aligned}
\phi(xby)=\phi(bxy)=\phi(xyb)&=-1,\\
\phi(yxb)=\phi(byx)=\phi(ybx)&=1,\qquad \phi(bbb)=-2.
\end{aligned}
$$
Then $\phi$ is the unique even $A$-linear functional with $\phi(T)=1$.
The algebra $\mathcal C_3$ is generated by
$s_1, s_2, e_1, e_2, E$. In addition to Brauer multiplication, the
defining relations are
$$
\Sigma=0,\qquad E^2=E,\qquad
s_iE=Es_i=E,\qquad e_iE=Ee_i=0\quad(i=1,2).
$$
The Brauer image has dimension $14$, and $\mathcal C_3$ has dimension
$15$. The Brauer operators generate $\mathcal C_n$ exactly for
$n=0,1,2$.
\end{proposition}

\begin{figure}[htbp]
\centering
\begin{tikzpicture}[x=0.92cm,y=0.92cm,
    strand/.style={line width=0.85pt,line cap=round},
    box/.style={draw,line width=0.65pt,minimum width=2.05cm,
                minimum height=0.40cm,inner sep=0pt}]
  \node[anchor=east,font=\small] at (-0.42,2.10) {outputs};
  \node[anchor=east,font=\small] at (-0.42,0) {inputs};

  \begin{scope}
    \node at (1,2.72) {$s_1$};
    \draw[strand] (0,0)--(1,2.10);
    \draw[strand] (1,0)--(0,2.10);
    \draw[strand] (2,0)--(2,2.10);
    \foreach \x in {0,1,2} {
      \fill (\x,0) circle (1.35pt);
      \fill (\x,2.10) circle (1.35pt);
    }
    \node[font=\small] at (1,-0.56) {interchange};
  \end{scope}

  \begin{scope}[shift={(3.65,0)}]
    \node at (1,2.72) {$e_1$};
    \draw[strand] (0,0) .. controls (0,0.92) and (1,0.92) .. (1,0);
    \draw[strand] (0,2.10) .. controls (0,1.18) and (1,1.18) .. (1,2.10);
    \draw[strand] (2,0)--(2,2.10);
    \foreach \x in {0,1,2} {
      \fill (\x,0) circle (1.35pt);
      \fill (\x,2.10) circle (1.35pt);
    }
    \node[font=\small] at (1,-0.56) {contract and insert};
  \end{scope}

  \begin{scope}[shift={(7.30,0)}]
    \node at (1,2.72) {$E$};
    \node[box] (phi) at (1,0.56) {$\phi$};
    \node[box] (tensor) at (1,1.54) {$T$};
    \foreach \x in {0,1,2} {
      \draw[strand] (\x,0)--(\x,0 |- phi.south);
      \draw[strand] (\x,0 |- tensor.north)--(\x,2.10);
      \fill (\x,0) circle (1.35pt);
      \fill (\x,2.10) circle (1.35pt);
    }
    \draw[densely dashed] (phi.north)--node[right,font=\small] {$\kk$} (tensor.south);
    \node[font=\small] at (1,-0.56) {project onto $\kk T$};
  \end{scope}
\end{tikzpicture}
\caption{Generators on $W^{\otimes3}$ in characteristic $3$. Read from
bottom to top. The crossing interchanges the first two factors with the
super sign. The lower arc evaluates the form on those factors, and the
upper arc inserts $d=\operatorname{coev}(1)$. Moving these operations
to the last two factors gives $s_2$ and $e_2$. In the last diagram,
$\phi$ sends the input to a scalar and the upper box sends $1$ to $T$.
Thus $E(v)=\phi(v)T$.}
\label{fig:centralizer-three}
\end{figure}
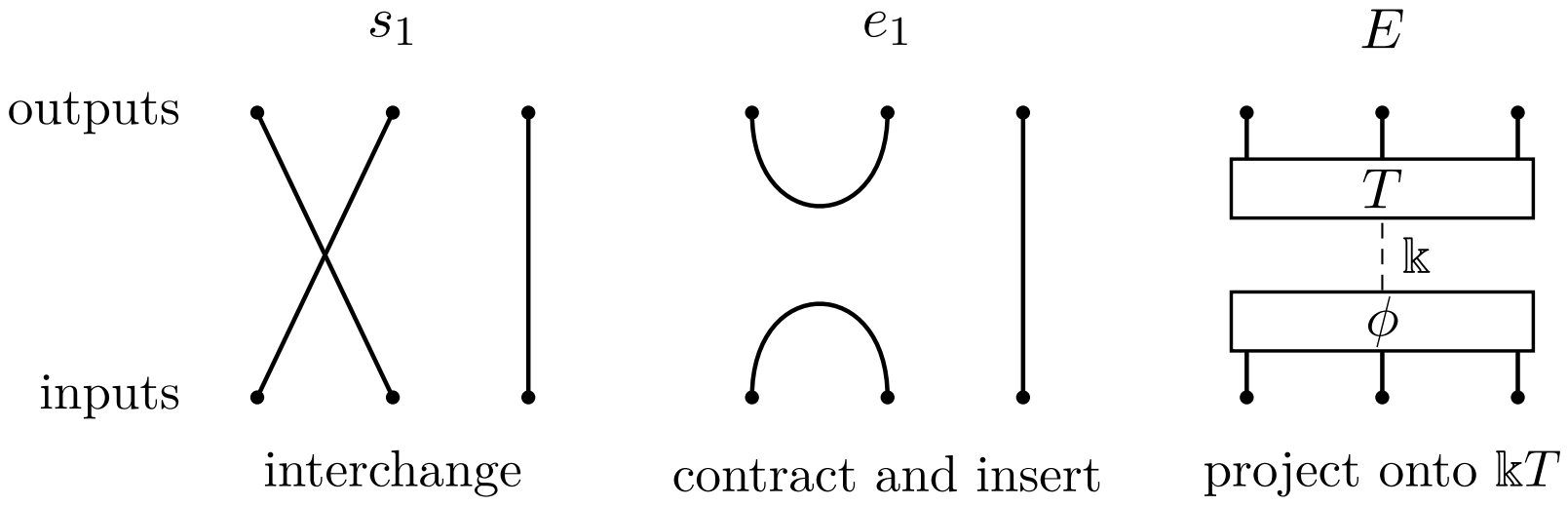

\begin{proof}
Figure~\ref{fig:centralizer-three} shows the operators $s_1,e_1,E$.
Theorem~\ref{thm:fundamental} gives
$$
W^{\otimes3}\cong L(0)\oplus(\Pi L(1))^{\oplus3}\oplus L(2)\oplus P(2).
$$
Only $L(0)$ has a trivial head or socle among these summands. Thus
$T$ spans the trivial summand and the space of even invariant
functionals is one-dimensional. The dimension formula in
Theorem~\ref{thm:centralizer-structure} gives
$1+3^2+1+2+2=15$.

Pair $T$ with an input word using the form on $W$. For a word
containing $x,b,y$, the only term of $T$ that can pair with it has
$x$ and $y$ exchanged. The two odd positions give a tensor sign
$-1$, and the two factors $(x,y)(y,x)$ give another $-1$.
Thus the value is the coefficient of the exchanged word in $T$.
For $b b b$ the value is $-2$. All other words pair to zero.
This gives exactly $\phi$ in the statement. Since the form and $T$
are invariant, $\phi$ is $A$-linear. Its value on $T$ is
$-6+4=-2=1$ in characteristic three. In particular $E^2=E$.
Since $s_i T=T$ and $\phi s_i$ also takes value $1$ on $T$, we have
$s_iE=Es_i=E$. Each $e_i$ factors through $W$. Both
$\Hom_A(\kk,W)$ and $\Hom_A(W,\kk)$ are zero, so $e_iE=Ee_i=0$.

We first prove that $\Sigma$ acts as zero. Under the identification of
endomorphisms with tensors in $W^{\otimes6}$, turn the three inputs
into outputs using coevaluation. A diagram then gives a tensor with
one copy of $d=bb-xy+yx$ in each of its three pairs. The signs are
those of the permutations of the six positions. Since $d$ is even
and fixed by the signed interchange, permuting positions just permutes
the $15$ matching tensors. Their sum is fixed by every signed permutation.

A word containing two $x$'s has coefficient zero in this sum.
Interchanging those two positions fixes the word and changes its sign.
The same holds for two $y$'s. Every word in the sum has integer weight
zero. It remains to check $b^{\otimes6}$ and words with one $x$, one
$y$, and four $b$'s. The coefficient of $b^{\otimes6}$ is $15$.
It suffices to put $x, y$ first in the second case. Those two positions
must be paired, and the four remaining positions can be paired in
three ways. The coefficient is $-3$. Both coefficients vanish in
characteristic three. This proves $\rho_3(\Sigma)=0$.

Now take any relation among the $15$ diagram operators. To compare
the coefficients of two permutations $\sigma$ and $\sigma\tau$, where
$\tau$ is a transposition, put $x$ in the two positions exchanged by
$\tau$ and $b$ in the third. Every contraction kills this word.
Only $\sigma$ and $\sigma\tau$ give the same output word as $\sigma$,
and their signs are opposite. Their coefficients in the relation are
therefore equal. Since transpositions generate the permutation group,
all six permutation coefficients are equal. Subtract that common
coefficient times $\Sigma$.

The remaining nine diagrams are independent. To isolate one of them,
put $x,y$ at the two inputs it contracts and $b$ at the remaining
input. Read the coefficient of the output with $x,y$ at the two
positions where it inserts $d$ and $b$ at the remaining output.
Only the chosen diagram contributes, with coefficient $1$ or $-1$.
Thus the kernel of $\rho_3$ is $\kk\Sigma$, and the image has
dimension $14$.

Suppose a linear combination $D$ of diagrams acts as $E$. Since
$s_iE=E$, we have $s_iD-D=\lambda_i\Sigma$ for $i=1,2$.
Left multiplication by $s_i$ fixes $\Sigma$ and changes the sign of
$s_iD-D$. Hence $2\lambda_i=0$, so $s_iD=D$. The six permutation
diagrams in $D$ must therefore have one common coefficient $a$.
Each permutation fixes $T$. Each of the nine other diagrams kills
$T$, since it is a product of a permutation, a contraction $e_1$,
and a permutation. Thus $D$ sends $T$ to $6aT=0$. This contradicts
$E(T)=T$. The $14$-dimensional Brauer image and $E$ therefore span
$\mathcal C_3$. The displayed relations reduce every word in the
generators to a linear combination of $14$ diagram classes and $E$.
Since these $15$ operators are independent, the relations are complete.

In degrees $0$ and $1$ the centralizer consists of scalars. In degree
$2$, the decomposition $W^{\otimes2}\cong L(0)\oplus W\oplus L(2)$
gives dimension $3$. The identity and $s_1$ send $xb$ to $xb$ and
$bx$, respectively. Also, $e_1(xb)=0$ and $e_1(bb)=d\ne0$. Thus
$1,s_1,e_1$ are independent and span $\mathcal C_2$.
For $n>3$, extend $E$ by the identity on the last $n-3$ factors.
Joining each of those inputs to its corresponding output gives
$(-1)^{n-3}E$. Doing this to a Brauer diagram gives a three-factor
Brauer diagram times a power of $-1$. Since $(-1)^{n-3}\ne0$ and
$E$ is outside the three-factor Brauer image, its extension is
outside the image in degree $n$.
\end{proof}
\section{The case \texorpdfstring{$p=3$}{p=3}}\label{sec:three}

In characteristic $3$ the simple labels are $0,1,2$. For example,
Theorem~\ref{thm:general} gives
$$
L(1)\otimes L(2)\cong L(1)\oplus\Pi P(2),\qquad
L(2)^{\otimes2}\cong L(0)\oplus\Pi P(1)\oplus P(2).
$$

\begin{theorem}\label{thm:count}
For $p=3$, the generating function for even and odd invariants is
$$
I(z,t)=1+\frac{z^2}{1-z-2z^2}
+\frac{z^5}{(1-z-2z^2)(1-3z+2(1-t)z^3)}.
$$
The total invariant dimensions in degrees $0,1,2$ are $1,0,1$,
respectively. For $n\ge3$,
$$
\dim_\kk(W^{\otimes n})^\g
=\frac{3^{n-3}+2^{n-1}+(-1)^n}{4}.
$$
\end{theorem}
\begin{proof}
The recurrence for $D_r$ gives
$D_1=1-z$, $D_2=1-2z$, $D_3=1-3z+z^2+z^3$.
Thus $(1+z)D_2=1-z-2z^2$ and
$D_3-z^2D_1-2tz^3=1-3z+2(1-t)z^3$.
Substitution in Theorem~\ref{thm:uniform-gf} gives $I(z,t)$.
Setting $t=1$ and putting the fractions over a common denominator gives
$$
I(z,1)=1+z^2+\frac{z^3}{4}
\left(\frac1{1-3z}+\frac4{1-2z}-\frac1{1+z}\right).
$$
For $n\ge3$, the coefficient of $z^{n-3}$ in the parentheses is
$3^{n-3}+4\cdot2^{n-3}-(-1)^{n-3}$. Dividing by $4$ gives the
stated formula.
\end{proof}

Keeping the two parities separate gives
$$
\begin{aligned}
I(z,t)={}&1+z^2+z^3+3z^4+6z^5+15z^6+36z^7+(91+2t)z^8\\
&+(232+14t)z^9+(603+72t)z^{10}+(1588+308t)z^{11}+O(z^{12}).
\end{aligned}
$$
In degree $8$ the even and odd invariant dimensions are $91$ and $2$,
for a total of $93$. By Theorem~\ref{thm:explicit}, a basis of the
odd invariant space in that degree is
$$
\Omega_+=q_-^5(w_0^{\otimes8}),\qquad
\Omega_-=q_+^5(w_2^{\otimes8}).
$$
Over $\mathbb C$ all invariants are even, with $R_8=91$ and $R_{11}=1585$.
The even dimension first changes in degree $11$, where it increases
from $1585$ to $1588$.

\paragraph*{Acknowledgments.}
We thank Vera Serganova for suggesting that we study the centralizers
of tensor powers of the natural module. We also thank Hans Wenzl for
reading the manuscript and pointing us to related work.

\paragraph*{AI disclosure.}
We used ChatGPT for editorial assistance and to help locate relevant references.
\begin{flushleft}
\small
\textit{Edward Janosko and Lilit Martirosyan}\\
Department of Mathematics and Statistics\\
University of North Carolina Wilmington\\
601 S. College Road, Wilmington, NC 28403-5970, USA\\[4pt]
\textit{Email:} \texttt{eddiejanosko@gmail.com} (Edward Janosko)\\
\textit{Email:} \texttt{martirosyanl@uncw.edu} (Lilit Martirosyan)
\end{flushleft}
\end{document}